\documentclass[12pt]{article}
\usepackage[colorlinks=true,linkcolor=blue,urlcolor=blue,citecolor=blue]{hyperref}
\usepackage{pgfplots}
\usepackage{mathrsfs}
\usepackage{amssymb}
\usepackage{amsmath}
\usepackage{amsfonts}
\usepackage{amstext}
\usepackage{amsthm}
\usepackage{tikz}
\usepackage{graphicx}
\usepackage{subfig}
\usepackage{color}
\usepackage{indentfirst,latexsym,bm}
\usepackage{mathrsfs}
\usepackage{cite}
\usepackage[all]{xy}
\usepackage{newlfont}
\usepackage{enumerate}
\numberwithin{equation}{section}
\theoremstyle{remark}\newtheorem*{remark*}{Remark}\theoremstyle{plain}
\newtheorem*{corollary*}{Corollary}
\newtheorem*{lemma*}{Lemma}
\newtheorem*{proposition*}{Proposition}
\newtheorem*{theorem*}{Theorem}
\allowdisplaybreaks[2]
\newtheorem{theorem}{Theorem}[section]
\newtheorem{lemma}[theorem]{Lemma}
\newtheorem{proposition}[theorem]{Proposition}

\theoremstyle{remark}
\newcommand{\R}{\mathbb R}
\newcommand{\dd}{\,\mathrm d}
\newcommand{\tr}{\operatorname{tr}}
\newcommand{\diver}{\operatorname{div}}

\usepackage{needspace}
\usetikzlibrary{arrows,positioning}

\begin{document}
\title{The P\'{o}lya--Szeg\H{o} buckling conjecture\\in dimensions forty-eight and above
\thanks{Research supported by NNSF of China (No. 12371110 and No. 12301133).}}

\author{
Guowei Dai\thanks{\protect\raggedright School of Mathematical Sciences,
Dalian University of Technology, Dalian 116024, P.R. China.
E-mail: \mbox{daiguowei@dlut.edu.cn}.}
\and
Yingxin Sun\thanks{\protect\raggedright School of Mathematical Sciences,
Dalian University of Technology, Dalian 116024, P.R. China.
E-mail: \mbox{sunyingxin2023@mail.dlut.edu.cn}.}
\and
Yong Zhang\thanks{\protect\raggedright School of Mathematical Sciences,
Jiangsu University, Zhenjiang 212013, P.R. China.
E-mail: \mbox{zhangyong@ujs.edu.cn}.}
}
\date{}

\maketitle
\renewcommand{\abstractname}{Abstract}

\begin{abstract}
We prove the P\'olya--Szeg\H{o} buckling conjecture in every
dimension $n\ge48$. Among open sets of prescribed finite volume,
the ball minimizes the first clamped buckling eigenvalue, with
equality precisely for balls from which a relatively closed
set of zero $H^2$ capacity has been removed. We construct a
nonlinear energy for a function of the deflection and its gradient.
Two tangent inequalities, both sharp on the first buckling mode
of the ball, reduce the proof to a quadratic form in the Hessian
and an isoperimetric inequality for superlevel sets. Estimates for
sums over the Bessel zeros yield the required coefficient bounds
uniformly in the dimension.
\end{abstract}


\section{Introduction}

The P\'olya--Szeg\H{o} conjecture for buckling states that, among
clamped plates of given area under uniform compression, the disk
has the smallest critical load \cite{PS,AL}. In $\R^n$ the
corresponding assertion is that replacing an open set by a ball
of equal volume can only decrease its first buckling eigenvalue.
We prove the assertion for $n\ge48$. Combined with our result
for $2\le n\le47$ \cite{DSZ}, this settles the conjecture for
all $n\ge2$.

Let $\Omega\subset\R^n$ be open with finite positive Lebesgue
measure $\left|\Omega\right|$. Its first buckling eigenvalue is
\[
 \Lambda_1\left(\Omega\right)=
 \inf_{0\ne U\in H_0^2\left(\Omega\right)}
 \frac{\int_\Omega\left|\Delta U\right|^2\dd x}
      {\int_\Omega\left|\nabla U\right|^2\dd x}.
\]
We work with real-valued functions. Here $\nabla$ and $\Delta$
denote the gradient and the Laplacian.
For $j=1,2$, membership in $H^j\left(\Omega\right)$ means that
the function and all its weak derivatives through order $j$ are
square integrable. The subspace $H_0^j\left(\Omega\right)$ is the
closure in $H^j\left(\Omega\right)$ of the smooth functions of
compact support in $\Omega$. We extend its elements by zero to
$\R^n$. On a smooth
bounded domain the corresponding equation and clamped boundary
conditions are
\[
 \Delta^2 U+\Lambda\Delta U=0\quad\text{in }\Omega,\qquad
 U=\partial_{\mathbf n}U=0\quad\text{on }\partial\Omega,
\]
where $\mathbf n$ is the exterior unit normal.

Let $B_R\left(x_0\right)=\left\{x\in\R^n:\left|x-x_0\right|<R\right\}$,
$B_R=B_R\left(0\right)$ and $\omega_n=\left|B_1\right|$.
Denote by $j_{\nu,1}<j_{\nu,2}<\cdots$ the positive zeros of
$J_\nu$, the Bessel function of the first kind with order $\nu$.
The ball has first buckling eigenvalue
$\Lambda_1\left(B_R\right)=j_{n/2,1}^2/R^2$ \cite{AL,DNT}.
For general open sets, even the removal of a set of measure zero
can restrict the admissible deflections. To describe the equality
case we use the Bessel capacities associated with
$H^s\left(\R^n\right)$ for $s=1,2$ \cite{AH}. For $E\subset\R^n$
these are given by
\[
 C_{s,2}\left(E\right)=\inf\left\{\left\|g\right\|_2^2:
 g\in L^2\left(\R^n\right),\quad g\ge0,\quad
 \mathcal G_s*g\ge1\ \text{on }E\right\},
\]
where $\mathcal G_s$ has Fourier transform
$\left(1+\left|\xi\right|^2\right)^{-s/2}$ and $*$ denotes convolution.

\Needspace{9\baselineskip}
Our main result is as follows.

\begin{theorem}\label{thm:high}
Suppose $n\ge48$. If $\Omega\subset\R^n$ is open and
$0<\left|\Omega\right|=\left|B_R\right|<\infty$, then
\[
 \Lambda_1\left(\Omega\right)\ge\Lambda_1\left(B_R\right)
 =\frac{j_{n/2,1}^2}{R^2}.
\]
Equality holds precisely when
$\Omega=B_R\left(x_0\right)\setminus E$ for some $x_0\in\R^n$
and a relatively closed subset $E$ of $B_R\left(x_0\right)$
such that $C_{2,2}\left(E\right)=0$.
\end{theorem}

No regularity or connectedness assumption on $\Omega$ is needed.
The distinction between volume and capacity is essential even
for a ball. Removing an interior sphere leaves its volume unchanged
but imposes a zero trace there, which the positive first buckling
mode of the ball cannot satisfy \cite{DNT,AH}.

Two difficulties arise if one tries to rearrange the deflection
directly. For $0\ne U\in H_0^2\left(\Omega\right)$ let $U^*$ be
the nonnegative radially decreasing function on the ball $B_R$
of volume $\left|\Omega\right|$ whose superlevel sets have the
same volumes as those of $\left|U\right|$. By the
P\'olya--Szeg\H{o} rearrangement inequality \cite{PS}, the
Dirichlet energy cannot increase. To conclude that the quotient
does not increase, one would also need
$U^*\in H_0^2\left(B_R\right)$ and a relative decrease in the
bending energy at least as large as that in the Dirichlet energy,
\[
 \frac{\int_{B_R}\left|\Delta U^*\right|^2\dd x}
      {\int_\Omega\left|\Delta U\right|^2\dd x}
 \le
 \frac{\int_{B_R}\left|\nabla U^*\right|^2\dd x}
      {\int_\Omega\left|\nabla U\right|^2\dd x}.
\]
In the plane Szeg\H{o} \cite{Szego50,Szego58} proved the
conjectured bound under a sign assumption on a first buckling
eigenfunction. One cannot impose
this assumption by taking absolute values. Even a smooth deflection
equal to $x_1$ near the origin has an absolute value whose second
derivative in $x_1$ has a singular part on $x_1=0$.

One can also seek to characterize a minimizing domain by its
boundary conditions. Ashbaugh and Bucur \cite{ABu} studied the
planar minimization problem, and Stollenwerk \cite{Stollenwerk}
proved existence of an open minimizer in arbitrary dimension.
Stollenwerk and Wagner \cite{SW} proved that a smooth minimizer
with connected boundary is a ball. Applying this characterization
requires information about the free boundary that existence alone
does not supply. In the plane, Lamboley and Nahon \cite{LN}
obtained regularity near boundary points at which the optimal set
has density less than one.

A spectral comparison avoids the regularity question. For a
bounded domain $\Omega$ of volume $\left|B_R\right|$, Payne's
inequality \cite[p.~523]{Payne} bounds $\Lambda_1\left(\Omega\right)$
from below by the second Dirichlet eigenvalue of $-\Delta$.
The Krahn--Szeg\H{o} inequality \cite{Krahn,AL} gives the minimum
of this second eigenvalue among bounded open sets of that volume.
It is attained on two disjoint balls of radius $2^{-1/n}R$.
Combining these two estimates, Ashbaugh and Laugesen
\cite[Section~4]{AL} extended the planar bound of Bramble and
Payne \cite{BP} to obtain
\[
 \Lambda_1\left(\Omega\right)\ge
 \frac{2^{2/n}j_{n/2-1,1}^2}{R^2}
 =2^{2/n}\frac{j_{n/2-1,1}^2}{j_{n/2,1}^2}\Lambda_1\left(B_R\right).
\]
The factor multiplying $\Lambda_1\left(B_R\right)$ tends to one
as $n\to\infty$ but is strictly less than one for every finite
$n$ \cite{AL}.

Comparison with the first Dirichlet eigenvalue
\[
 \lambda_1^{\mathrm D}\left(\Omega\right)=
 \inf_{0\ne v\in H_0^1\left(\Omega\right)}
 \frac{\int_\Omega\left|\nabla v\right|^2\dd x}
      {\int_\Omega v^2\dd x}
\]
offers a way to avoid this loss. By the Faber--Krahn inequality
\cite{PS,BDV}, for $\left|\Omega\right|=\left|B_R\right|$ we have
$\lambda_1^{\mathrm D}\left(\Omega\right)\ge
\lambda_1^{\mathrm D}\left(B_R\right)=j_{n/2-1,1}^2/R^2$.
Thus it would suffice to show that the ball minimizes the ratio
of the buckling and Dirichlet eigenvalues. Tang and Zhang \cite{TZ}
announced the sharp ratio bound in the plane. In
\cite[Theorem~1.1 and Corollary~1.2]{DSZ} we proved
\[
 \Lambda_1\left(\Omega\right)\ge
 \frac{j_{n/2,1}^2}{j_{n/2-1,1}^2}\lambda_1^{\mathrm D}\left(\Omega\right)
 \qquad\left(2\le n\le47\right)
\]
and thereby obtained the volume inequality in this range.

The planar construction of Tang and Zhang
\cite[Sections~2 and~7]{TZ} and our argument in \cite{DSZ}
both use a first-order trial function of the form
\[
 F=\left|\nabla U\right|f\left(\frac{\left|U\right|}
                                      {\left|\nabla U\right|}\right),
\]
with $f$ positive and $F$ extended continuously to $\nabla U=0$.
Adding two divergence terms with zero integral reduces the energy
comparison to a quadratic form in the second derivatives of $U$.
Within the Hessian $D^2U$, the critical interaction is between
the second derivative along the gradient and the trace of $D^2U$
on the orthogonal complement.

The determinant of this two-dimensional block explains the role
of $48$ in Theorem~\ref{thm:high}. We computed its expansion
near the boundary of the ball in \cite[Proposition~5.9]{DSZ}.
For the coefficients used there, the leading term has the sign of
\[
 3\left(j_{n/2,1}^2-j_{n/2-1,1}^2\right)-4\left(n-1\right).
\]
In \cite[Section~5.4]{DSZ} we showed that the sign changes
from positive to negative between dimensions $47$ and $48$ and
stays negative for all $n\ge48$. Thus the form is indefinite
near the boundary throughout the range of Theorem~\ref{thm:high}.
No refinement of the estimates for this determinant can restore
positivity. The validity of the sharp ratio bound in these
dimensions remains a separate question. The radial estimates
for the volume problem in Section~\ref{sec:signs} also apply in
dimensions $46$ and $47$.

The key to the volume problem is the freedom to choose the image
of the first buckling mode. To see this, normalize
$\left|\Omega\right|=\omega_n$. We seek $f$ and a function
$\Psi$ on $\left[0,\infty\right)$ such that every real
$U\in H_0^2\left(\Omega\right)$ satisfies
\[
 0\le
 \int_{\left\{F>0\right\}} F^2
 \Psi\left(\frac{\left|\nabla F\right|}{F}\right)\dd x
 \le \int_\Omega\left(\left|\Delta U\right|^2
             -j_{n/2,1}^2\left|\nabla U\right|^2\right)\dd x .
\]
For the quadratic choice
$\Psi\left(v\right)=v^2-j_{n/2-1,1}^2$, the lower bound follows
from Faber--Krahn for nonnegative $F\in H_0^1\left(\Omega\right)$.
On $B_1$ the right side vanishes for the positive first buckling
mode $u$ \cite{DNT}. Equality in the Dirichlet variational principle
then forces the image of $u$ to be a first Dirichlet eigenfunction.
The volume constraint leaves us free to seek a different density
whose integral is nonnegative for every nonnegative
$F\in H^1\left(\R^n\right)$ with
$\left|\left\{F>0\right\}\right|\le\omega_n$. We choose $f$ and
$\Psi$ together so that this lower bound and the upper bound are
both attained on the ball.

Two ways of recovering the radius on the ball explain how the
same energy can yield both bounds. Writing a prime for the radial
derivative, we know from \cite[Lemma~2.1]{DSZ} that
$s=u/\left|u'\right|$ decreases strictly from infinity to zero as $r$
increases from zero to one. Thus prescribing the image
$\phi=\left|u'\right|f\left(s\right)$ fixes $f$ on the entire
positive half-line. If $\phi$ is strictly decreasing, the volume
of each superlevel set also determines its radius, since
\[
 \left|\left\{x\in B_1:\phi\left(\left|x\right|\right)>
                       \phi\left(r\right)\right\}\right|=\omega_n r^n .
\]
For a general deflection the radius given by
$\left|U\right|/\left|\nabla U\right|$ and the radius given by
the volume of the strict superlevel set of $F$ need not agree.
We use the former for the upper estimate and the latter for the
lower estimate. For each fixed radius $0<r<1$ the two tangent
bounds are exact at the same value
\[
 \frac{\left|\nabla F\right|}{F}=y\left(r\right),
 \qquad y\left(r\right)=-\frac{\phi'\left(r\right)}{\phi\left(r\right)} .
\]

For the upper bound we require $z\mapsto\Psi\left(\sqrt z\right)$
to be concave. Its tangent at $y\left(r\right)^2$ gives a
quadratic upper bound in $\left|\nabla F\right|$. The crucial
choice is the coefficient
$G$ of the second divergence term. We impose $G\left(1\right)=0$
and $G'\left(1\right)=-2/3$ to cancel the constant term in the
boundary expansion in Section~\ref{sec:energy}, and keep
$\left(n-1\right)G$ uniformly bounded. Once we normalize $f$
by $f\left(0\right)=1$, the equality conditions determine $\phi$
and the slope of $\Psi$. Choosing $G$ first allows us to control
the mixed term in the Hessian while preserving equality on the ball.

For the lower bound we require $\Psi$ to be convex. Its tangent
at $y\left(r\right)$ is affine in $\left|\nabla F\right|/F$.
Assigning the radius $r$ by superlevel volume is familiar from
the method of Bossel and Daners for Robin eigenvalues
\cite{Bossel,Daners}. Bucur and Daners \cite[Section~5]{BD}
use this rule to transfer a radial weight to the level sets of
an eigenfunction. In the buckling problem this weight must also
be compatible with the quadratic upper bound.

The compatibility can be seen in a single radial identity.
If $2h\left(r\right)=\Psi'\left(y\left(r\right)\right)$ is the
slope of the lower tangent, our construction gives
\[
 2yh-\Psi\left(y\right)
 =h'+\frac{n-1}{r}h
 =\frac{1}{r^{n-1}}\left(r^{n-1}h\right)' .
\]
The left side is the negative of the intercept of the lower
tangent. Integrating it over $B_r$ gives the surface area of
$B_r$ times $h\left(r\right)$ for $0<r<1$.

For each $v\ge0$ choose $R\left(v\right)$ so that $B_{R\left(v\right)}$
and $\left\{F>v\right\}$ have equal volume. Since $R\left(0\right)$
may equal $1$ and $h$ is unbounded there, we fix $0<\rho<1$.
On the level $F=v$ we choose the radius $\rho R\left(v\right)$
and apply the lower tangent with $\nabla F$ replaced by
$\nabla F/\rho$. By coarea, the gradient term is the integral
of the perimeters of $\left\{F>v\right\}$ with weight
$2v h\left(\rho R\left(v\right)\right)/\rho$. The radial identity
gives an upper bound for the subtracted term, with the same
weight multiplying the surface areas of the corresponding balls.
Since $2yh-\Psi\left(y\right)$ increases with $r$, this bound
holds even for levels of positive measure.
We apply the isoperimetric inequality before letting $\rho\uparrow1$.
In the equality case the level sets determine a ball up to a null
set, and the clamped trace of $u$ determines which points can be
removed.

It remains to make $h$ increasing and $h/y$ decreasing, as
required by the two tangent bounds, while keeping the Hessian
form positive throughout $0<r<1$ in all the dimensions under
consideration. An asymptotic
estimate for fixed $r$ would leave open the sign near $r=1$,
where the obstruction to the pointwise Dirichlet comparison
occurs. We isolate the factor corresponding to the first Bessel
zero in the product for $\left|u'\right|$. This accounts for the
boundary singularity of its logarithmic derivative explicitly
and allows us to estimate the remaining terms uniformly.

The rest of the paper is organized as follows.
We construct the energy and prove the upper bound in
Section~\ref{sec:energy}, subject to the radial estimates of
Lemma~\ref{hi:signs}. Section~\ref{sec:levels} establishes the lower bound
by the coarea formula and completes the proof of
Theorem~\ref{thm:high}, including the equality case.
In Section~\ref{sec:signs} we prove Lemma~\ref{hi:signs} by
separating the first Bessel zero from the remaining zeros. A
third moment identity for the latter controls the term in the
determinant whose sign is not determined by the first two moments.

\section{A comparison energy adapted to the ball}\label{sec:energy}

We assume $n\ge46$ throughout the estimates. Lemma~\ref{hi:mom}
will use this restriction in two bounds involving the Bessel zeros. We use the Bessel equation, the recurrence relations and
the product formula in
\cite[Sections 10.2, 10.6 and 10.21]{DLMF}.
By the scaling law $\Lambda_1\left(t\Omega\right)=
t^{-2}\Lambda_1\left(\Omega\right)$ for $t>0$, we may work on the
scale $\left|\Omega\right|=\omega_n$.
Put $m=n-1$, $\nu=n/2$ and $b=j_{\nu,1}^2$. A prime on a radial
function denotes differentiation in $r$, and a dot denotes
$r\,\mathrm d/\mathrm dr$.
Let $p$ be the positive multiple of
$r^{1-\nu}J_\nu\left(\sqrt b\,r\right)$
for which $p'\left(1\right)=-1$. Set
\[
 u\left(r\right)=\int_r^1p\left(v\right)\dd v,\quad
 s=\frac up,\quad A=-\frac{p'}p,\quad C=-\frac1r,\qquad 0<r<1.
\]
The Bessel equation gives
$p''+mp'/r+\left(b-m/r^2\right)p=0$. Thus $u$ is the positive
first clamped buckling mode of $B_1$ \cite[Theorem~6.1]{DNT}, and
\[
 A'=A^2+mCA+b-mC^2,\qquad s'=sA-1<0.
\]
As in \cite[Lemma~2.1]{DSZ}, we obtain $s'<0$ from the strict
logarithmic concavity of $p$. The product
\[
 p\left(r\right)=p'\left(0\right)r
 \prod_{i\ge1}\left(1-\frac{br^2}{j_{\nu,i}^2}\right)
\]
gives $\left(\log p\right)''<0$ term by term. In particular
$A'>0$. If $A\left(r\right)>0$, then for $r<v<1$ we have
$p\left(v\right)\le p\left(r\right)
\exp\left(-A\left(r\right)\left(v-r\right)\right)$.
Integration gives $sA<1$. The same inequality is immediate
when $A\le0$. The simple zeros of $p$ at $0$ and $1$ give
$s\to\infty$ and $s\to0$, respectively. Thus $s$ is a smooth
coordinate on the open radial interval. We write a subscript
$s$ for differentiation in this coordinate. In particular
$\left(1-sA\right)G_s=-G'$ for any differentiable profile $G$.

The functions $A$ and $C$ describe the Hessian of the ball mode.
Dividing the Hessian of $u$ by $p$ gives the radial eigenvalue
$u''/p=A$ and the tangential eigenvalue $u'/\left(rp\right)=C$
with multiplicity $m$. Our aim is to make these the equality
values in a pointwise quadratic inequality.

The second divergence term controls the product of the second
derivative in the gradient direction and the sum of the $m$
tangential second derivatives. Its coefficient $G$ must therefore account for the
multiplicity $m$ as well as the behavior of $A$ at the boundary.
We choose $G$ and define the associated profiles by
\begin{align*}
 G&=\frac{1-r^2}{3\left(1+m\left(1-r^2\right)/16\right)},\\
 L&=G'-\left(2A+\left(m-2\right)C\right)G+A-2C,\qquad
 D=A'+mC^2G,\\
 y&=A+\frac{D-L'}{2L},\qquad
 t=\frac{s}{r\left(1-sA\right)},\quad
 E=\frac{1+\left(m-1\right)G}{m}.
\end{align*}
To see the role of the coefficient $1/3$, suppose
$G=\kappa\left(1-r\right)+O\left(\left(1-r\right)^2\right)$
with a differentiable expansion at $1$. Since
$A=\left(1-r\right)^{-1}+O\left(1\right)$, we have
$L-A=2-3\kappa+O\left(1-r\right)$. The choice $\kappa=2/3$
cancels the constant term. The denominator of $G$ also gives
$mG\le16/3$ throughout the interval.

Differentiating the equation for $A'$ and using $C'=C^2$ yields
\[
 A''=\left(2A+mC\right)A'+mC^2\left(A-2C\right).
\]
Consequently $D>0$ and
\begin{equation}\label{hi:compat}
 \begin{aligned}
 D'-\left(2A+mC\right)D
 &=mC^2\left\{A-2C+G'-\left(2A+\left(m-2\right)C\right)G\right\}\\
 &=mC^2L .
 \end{aligned}
\end{equation}

The first inequality below gives the two monotonicity properties
needed for the energy, and the second gives positivity of the
quadratic form in the Hessian. We defer the proof to
Section~\ref{sec:signs}.
\begin{lemma}\label{hi:signs}
On $0<r<1$ one has $L>0$, $y>0$ and
\begin{equation}\label{hi:ineq}
 \frac{y'}{y}>\frac DL,\qquad
 \frac Ly\left(\frac{1-sy}{1-sA}\right)^2+
 \frac{\left(2G+t\dot G\right)^2}{4E}<1.
\end{equation}
\end{lemma}

To see how $G$ determines the energy, write
$\phi\left(r\right)=p\left(r\right)f\left(s\left(r\right)\right)$
and require $\phi'/\phi=-y$. In radial identities we abbreviate
$f\left(s\left(r\right)\right)$ to $f$, so $f'=s'f_s$ and
$f'/f=A-y$. We seek a lower tangent of slope $2h$ at $y$.
The completion of squares in Proposition~\ref{hi:upper} calls for
$hf^2=L$ and $h'f^2=D$. Differentiating the first relation gives
\[
 h'f^2=L'-2L\frac{f'}{f}=L'-2L\left(A-y\right).
\]
Equating this expression to $D$ gives the formula for $y$ above.

To normalize $f$ at $s=0$, consider the limit $r\uparrow1$.
Writing $\delta=1-r$, we have
\[
 p=\delta+\tfrac m2\delta^2+O\left(\delta^3\right),\quad
 A=\delta^{-1}+\tfrac m2+O\left(\delta\right),\quad
 G=\tfrac23\delta+O\left(\delta^2\right).
\]
Indeed, $p''\left(1\right)=m$ by the equation for $p$.
The cancellation in $L-A$ gives $L-A=O\left(\delta\right)$,
so $D-L'=mC^2G-\left(L-A\right)'=O\left(1\right)$ and
$y-A=O\left(\delta\right)$. The normalization $f\left(0\right)=1$
therefore gives
\[
 f\left(s\left(r\right)\right)=
 \exp\left(\int_r^1\left(y\left(v\right)-A\left(v\right)\right)\dd v\right).
\]
With $\phi=p f$ as above, define
\[
 h\left(r\right)=\frac{L\left(r\right)}{f\left(s\left(r\right)\right)^2}.
\]
Then $\phi'=-y\phi$ and \eqref{hi:ineq} gives
$0<h'/h=D/L<y'/y$. Thus $h$ increases and $h/y$ decreases.
At the outer endpoint,
$f=1+O\left(\delta^2\right)$, $\phi/\delta\to1$ and
$h\sim y\sim1/\delta$.

At $0$, $p=p'\left(0\right)r+O\left(r^3\right)$ and
$rL=1+mG\left(0\right)+O\left(r^2\right)$.
Set $w=1+rA$. Then $w=O\left(r^2\right)$ and
$\dot w=w^2-\left(m+1\right)w+br^2$.
Using $rL=\left(1-2G\right)w+1+mG+\dot G$ in the formula for
$y$, we obtain
\begin{align*}
 r^2Ly&=\left(w-1\right)rL+
 \tfrac12\left\{r^2D+rL-r\left(rL\right)'\right\}\\
 &=\left(1-G\right)w^2+Gbr^2+
 \tfrac12\left(4w-m-1\right)\dot G-\tfrac12\ddot G .
\end{align*}
Here $\dot G=-2r^2/\left(3\left(1+m/16\right)^2\right)
+O\left(r^4\right)$ and $\ddot G=2\dot G+O\left(r^4\right)$.
Thus the coefficient of $r^2$ in $r^2Ly$ is
$bG\left(0\right)+\left(m+3\right)/\left(3\left(1+m/16\right)^2\right)>0$.
It follows that $y$ vanishes linearly at zero. Hence $\phi$ has
a finite positive limit there. Since $h=Lp^2/\phi^2$, we also have
\[
 h=h'\left(0\right)r+O\left(r^3\right),\qquad
 h'\left(0\right)=\frac{\left(1+mG\left(0\right)\right)p'\left(0\right)^2}
 {\phi\left(0\right)^2}>0.
\]
The expansions used above may be differentiated, since after the
displayed leading powers are removed the functions are analytic
at each endpoint.

By \eqref{hi:ineq}, $y$ increases strictly from zero to infinity.
We can thus define $\Psi$ on $\left[0,\infty\right)$ by
\begin{equation}\label{hi:psi}
 \Psi\left(y\left(r\right)\right)=2y\left(r\right)h\left(r\right)-K\left(r\right),
 \qquad K=h'+mh/r ,
\end{equation}
with $\Psi\left(0\right)=-nh'\left(0\right)<0$.
By \eqref{hi:compat},
\[
 f^2 K'=D'-2\left(A-y\right)D+\frac{mD}{r}-\frac{mL}{r^2}
 =2yD .
\]
Thus $K'=2yh'$. Differentiating \eqref{hi:psi} cancels the terms
$2yh'$ and $K'$ and gives $\Psi'\left(y\right)=2h$.

For $q\ge0$ define the comparison density
\[
 \mathcal I\left(q,\xi\right)=q^2\Psi\left(\left|\xi\right|/q\right)
 \quad\left(q>0,\ \xi\in\R^n\right),\qquad
 \mathcal I\left(0,\xi\right)=\left|\xi\right|^2.
\]
Since $\Psi'\left(y\right)/\left(2y\right)=h/y$ is bounded
and tends to $1$ at the outer endpoint, integration gives
$\Psi\left(y\right)/y^2\to1$ as $y\to\infty$. Thus $\mathcal I$
is continuous and bounded in absolute value by a constant times
$q^2+\left|\xi\right|^2$. The monotonicity of $h$ makes $\Psi$ convex,
whereas that of $h/y$ makes $z\mapsto\Psi\left(\sqrt z\right)$
concave. Taking tangents at $y$ and $y^2$, respectively, gives
\begin{equation}\label{hi:tangents}
 2hq\left|\xi\right|-Kq^2
 \le \mathcal I\left(q,\xi\right)
 \le B\left|\xi\right|^2+\left(yh-K\right)q^2,
\end{equation}
where $B=h/y$. In fact, at $q>0$ the two affine functions of the
variable $v=\left|\xi\right|/q$ and of its square are
$\Psi\left(y\right)+2h\left(v-y\right)$ and
$\Psi\left(y\right)+B\left(v^2-y^2\right)$, respectively.
The inequalities at $q=0$ follow by continuity.
By \eqref{hi:psi}, both bounds are equalities at $\left|\xi\right|=yq$.
In particular the image $p f=\phi$ of the buckling mode satisfies
$\left|\phi'\right|=y\phi$, and
\[
 r^m\phi^2\Psi\left(y\right)
 =-\left(r^m h\phi^2\right)' .
\]
The primitive vanishes at both endpoints by the expansions above.
Radial integration therefore gives
$\int_{B_1}\mathcal I\left(\phi,\nabla\phi\right)\dd x=0$.

We combine the quadratic upper bound with two divergence terms,
following Tang and Zhang \cite[Section~7]{TZ}. In the plane
the second divergence involves the cofactor matrix of $D^2U$.
In dimension $n$ we use $\left(\Delta U\right)I_n-D^2U$, as
in \cite[Sections~2 and~5.2]{DSZ}. Here $I_n$ is the identity
matrix. Each column of this tensor has zero divergence. Although
the coefficient $B$ in \eqref{hi:tangents} depends on the local
ratio $s$, we apply the tangent bound pointwise and never
integrate the term $B\left|\nabla F\right|^2$ by parts. Thus no
derivative of $B$ occurs.

\begin{proposition}\label{hi:upper}
For $U\in H_0^2\left(\Omega\right)$ let $P=\left|\nabla U\right|$
and $F=P f\left(\left|U\right|/P\right)$, with continuous extension
at $P=0$. Then $F\in H_0^1\left(\Omega\right)$ and
\[
 \int_\Omega\mathcal I\left(F,\nabla F\right)\dd x
 \le\int_\Omega\left(\left|\Delta U\right|^2-b\left|\nabla U\right|^2\right)\dd x .
\]
Moreover $F>0$ wherever $\left|U\right|+P>0$, up to null sets.
\end{proposition}
\begin{proof}
Define the coefficient of the first divergence by
$\mathfrak b=-A-mCG+L$. Extend $f,G$ evenly and $\mathfrak b$
oddly in $s$. At $r=1$, $s\sim\delta/2$ and
$\mathfrak b=O\left(\delta\right)$, so the extensions are
continuous and have bounded one-sided derivatives at $s=0$.
At $r=0$ we have
\[
 s=\frac{u\left(0\right)}{p'\left(0\right)r}+O\left(r\right),
 \qquad \mathfrak b=\frac{2\left(1+mG\left(0\right)\right)}r+O\left(r\right).
\]
In particular, as $s\to+\infty$,
\[
 f=c_f s+O\left(1/s\right),\quad
 \mathfrak b=c_b s+O\left(1/s\right),\quad
 G=G\left(0\right)+O\left(1/s^2\right),
\]
where $c_f=\phi\left(0\right)/u\left(0\right)>0$ and
$c_b=2\left(1+mG\left(0\right)\right)p'\left(0\right)/u\left(0\right)$.
The values at zero in these constants are radial values at $r=0$.
For $\xi\in\R^n$ and $v\in\R$ consider the three maps
\[
 \left|\xi\right| f\left(v/\left|\xi\right|\right),\qquad
 \left|\xi\right|\mathfrak b\left(v/\left|\xi\right|\right),\qquad
 G\left(v/\left|\xi\right|\right)\xi .
\]
At $\xi=0$ their continuous extensions are
$c_f\left|v\right|$, $c_bv$ and $0$.
The differentiated expansions at both endpoints bound
$f_s,f-sf_s,\mathfrak b_s,\mathfrak b-s\mathfrak b_s,G,G_s,sG_s$.
For instance, for $s=v/\left|\xi\right|$ the first map has
derivatives $f_s$ in $v$ and
$\left(f-sf_s\right)\xi/\left|\xi\right|$ in $\xi$.
The last map has derivatives $G_s\xi/\left|\xi\right|$ and
$GI_n-sG_s\xi\xi^{\mathsf T}/\left|\xi\right|^2$,
so all first derivatives are bounded off $v=0$ and $\xi=0$.
As in \cite[Section~5.2]{DSZ}, we split each line segment at its
intersections with these sets and use the explicit restrictions
on segments contained in either set. This proves global Lipschitz
continuity.

For $P>0$ evaluate the extended profiles at $s=U/P$ and set
\[
 W=P\mathfrak b\nabla U,\qquad V=G\nabla U,\qquad
 T_1\left(H\right)=\left(\tr H\right)I_n-H,\qquad H=D^2U .
\]
Both vector fields are zero at $P=0$. We first compute on
$\left\{U>0,P>0\right\}$. In an orthonormal frame with first
vector $\mathbf e=\nabla U/P$, write
\[
 H=\begin{pmatrix} X&\zeta^{\mathsf T}\\ \zeta&S\end{pmatrix},
 \qquad \tau=\tr S,\qquad S_0=S-\frac{\tau}{m}I_m.
\]
Thus $S_0$ is the trace-free part of the tangential block.
The coefficients of the normal and tangential derivatives below
are expressed in terms of
\[
 g=f-sf_s=f\frac{1-sy}{1-sA},\qquad
 d=2G-sG_s=2G+t\dot G,\qquad \alpha=1-Bg^2 .
\]
Indeed $s'f_s=f\left(A-y\right)$, so $f_s+Ag=yf$.
We use the matrix inner product
$H_1:H_2=\tr\left(H_1^{\mathsf T}H_2\right)$ and the corresponding
Frobenius norm.
Since $\nabla P=H\mathbf e$ and
$\nabla s=\mathbf e-sH\mathbf e/P$ at these points, we have
\begin{align*}
 \left|\nabla F\right|^2&=\left(f_sP+gX\right)^2+g^2\left|\zeta\right|^2,\\
 \diver W&=\mathfrak b_sP^2+\left(2\mathfrak b-s\mathfrak b_s\right)PX
 +\mathfrak bP\tau,\\
 T_1\left(H\right):DV&=dX\tau+G\left(\tau^2-\left|S\right|^2\right)
 -d\left|\zeta\right|^2+G_sP\tau .
\end{align*}
For the last line, the product rule gives
\[
 T_1\left(H\right):DV
 =G T_1\left(H\right):H+PG_s\,\nabla s\cdot T_1\left(H\right)\mathbf e .
\]
Indeed,
\[
 T_1\left(H\right):H
 =\left(\tr H\right)^2-\left|H\right|^2
 =2X\tau+\tau^2-\left|S\right|^2-2\left|\zeta\right|^2 .
\] In the second term use
$\mathbf e^{\mathsf T}T_1\left(H\right)\mathbf e=\tau$
and $\mathbf e^{\mathsf T}HT_1\left(H\right)\mathbf e
=X\tau-\left|\zeta\right|^2$.

We now combine these expressions with the upper bound in
\eqref{hi:tangents}. Since
$\left|S\right|^2=\left|S_0\right|^2+\tau^2/m$,
the terms quadratic in $X,\tau$ are
$\alpha X^2+dX\tau+E\tau^2$. The terms involving $P$ must
translate the minimum to $X=AP$, $\tau=mCP$. To check this,
first use the definitions of $L,D,\mathfrak b$ to obtain
\begin{align*}
 G'&=\mathfrak b+2\left(A+\left(m-1\right)C\right)G+2C,\\
 \mathfrak b_s+mCG_s&=\frac{L'-D}{s'}
 =2Byf f_s,\qquad
 \left(K-yh\right)f^2=D-mCL-yL .
\end{align*}
In the second line we used $Byf^2=L$ and
$L'-D=2L\left(A-y\right)$. The coefficient of $PX$ satisfies
\begin{align*}
 &2\mathfrak b-s\mathfrak b_s-2Bf_sg+2\alpha A+dmC\\
 &\quad=2L-s\left(\mathfrak b_s+mCG_s\right)-2Bg\left(f_s+Ag\right)\\
 &\quad=2L-2Byf\left(sf_s+g\right)=0 .
\end{align*}
For $P\tau$, the corresponding cancellation is
\[
 \mathfrak b+G_s+dA+2EmC
 =\mathfrak b-G'+2AG+2\left(1+\left(m-1\right)G\right)C=0 .
\]
Finally, $-Bf_s^2+2Byf f_s=yL-BA^2g^2$, since $yf-f_s=Ag$.
Subtracting the desired coefficient of $P^2$ gives
\begin{align*}
 &-b-Bf_s^2+\left(K-yh\right)f^2+\mathfrak b_s
 -\alpha A^2-dmAC-Em^2C^2\\
 &\quad=D-b-A^2-mCL+mCG'-2mACG-Em^2C^2\\
 &\quad=D-\left(A^2+mCA+b-mC^2\right)-mC^2G=0 .
\end{align*}
The penultimate step uses the formula for $L$.
Consequently the full identity is
\begin{align*}
 &\left|H\right|^2-bP^2-B\left|\nabla F\right|^2+
 \left(K-yh\right)F^2+\diver W+T_1\left(H\right):DV\\
 &\quad=\alpha\left(X-AP\right)^2
 +d\left(X-AP\right)\left(\tau-mCP\right)+E\left(\tau-mCP\right)^2\\
 &\qquad+\left(2-Bg^2-d\right)\left|\zeta\right|^2
 +\left(1-G\right)\left|S_0\right|^2 .
\end{align*}
The second inequality in \eqref{hi:ineq} reads
$Bg^2+d^2/\left(4E\right)<1$. Thus
$\alpha E-d^2/4>0$ and the quadratic form in the first line
on the right is positive definite. Since $0<G<1$ and $0<E<1$,
\[
 2-Bg^2-d>1+d^2/\left(4E\right)-d
 =1-E+\left(d-2E\right)^2/\left(4E\right)>0.
\]
By the upper tangent in \eqref{hi:tangents}, it follows that
\begin{equation}\label{hi:local}
 \mathcal I\left(F,\nabla F\right)
 \le\left|H\right|^2-bP^2+\diver W+T_1\left(H\right):DV .
\end{equation}
Replacing $U$ by $-U$ leaves $F,W$ unchanged and reverses the
signs of both $V$ and $H$. Thus \eqref{hi:local} also holds
on $\left\{U<0,P>0\right\}$.

For the weak derivatives used here we invoke the Sobolev chain
rule, locality and approximation \cite[Chapter 2]{Ziemer}.
The Lipschitz compositions $F,P\mathfrak b,V$ belong to
$H_0^1\left(\Omega\right)$ componentwise. Indeed, approximate $U$
in $H^2$ by compactly supported smooth functions. The corresponding
compositions have compact support in $\Omega$, converge in $L^2$
and are bounded in $H^1$, so weak closure gives the assertion.
Products of $H^1$ functions have integrable weak first derivatives.
In particular $W\in W^{1,1}\left(\R^n\right)$, the space of
integrable functions with integrable weak first derivatives.
We claim that
\[
 \int_{\R^n}\diver W\dd x=0,\qquad
 \int_{\R^n}T_1\left(H\right):DV\dd x=0 .
\]
For the first identity, integrate against a smooth cutoff equal
to one on $B_R$, supported in $B_{2R}$ and with gradient bounded
by a constant times $1/R$. After integration by parts, the absolute
value is at most a constant times
$R^{-1}\int_{\R^n}\left|W\right|\dd x$, which tends to zero.
For the second identity, the divergence of each column of
$T_1\left(H\right)$ vanishes in distributions by commutation of
weak derivatives. Testing first with smooth compactly supported
vector fields and then passing to $V$ in $H^1$ is legitimate
since $T_1\left(H\right)\in L^2$.

Sobolev locality means that weak gradients of two Sobolev functions
agree almost everywhere on any measurable set where the functions
agree. Hence $P=0$ almost everywhere on $\left\{U=0\right\}$.
On $\left\{P=0\right\}$ apply locality to the components of
$\nabla U$, $V$ and $W$ to obtain $H=DV=DW=0$ almost everywhere
there. Since $F=c_f\left|U\right|$ on this set, $\nabla F=0$
there as well. Inequality \eqref{hi:local} thus reduces to
$\Psi\left(0\right)F^2\le0$.
Integrating \eqref{hi:local} over $\R^n$ and using the zero
extensions now proves the assertion, since two integrations by
parts followed by approximation give
\[
 \int_\Omega\left|D^2U\right|^2\dd x
 =\sum_{i,j=1}^n\int_\Omega U_{ii}U_{jj}\dd x
 =\int_\Omega\left|\Delta U\right|^2\dd x .
\]
Here $U_{ii}$ denotes the second weak derivative in $x_i$.
\end{proof}

\section{Level sets and equality}\label{sec:levels}

For the lower bound we choose a single radius on each level of
$F$, following Bucur and Daners \cite[Section~5]{BD}. Let
$F\in H^1\left(\R^n\right)$ be nonnegative with positivity set of
finite measure. For $v\ge0$ write $E_v=\left\{F>v\right\}$ and define
$R\left(v\right)$ by $\omega_nR\left(v\right)^n=\left|E_v\right|$. Write
$\operatorname{Per}\left(E\right)$ for the perimeter of a measurable
set, the total variation of the distributional gradient of its
indicator. The lower tangent in \eqref{hi:tangents} converts the
comparison into the isoperimetric inequality on the sets $E_v$.

\begin{proposition}\label{hi:lower}
If $0<\left|E_0\right|\le\omega_n$, then
$\int_{\R^n}\mathcal I\left(F,\nabla F\right)\dd x\ge0$.
Equality implies that $E_0$ coincides almost everywhere with a
unit ball.
\end{proposition}
\begin{proof}
If $F$ attains its essential supremum on a set of positive
measure, then $R\left(F\right)=0$ on that set. The lower
bound in \eqref{hi:tangents} extends to $r=0$ by continuity.
Indeed, $h\left(0\right)=y\left(0\right)=0$ and
$K\left(0\right)=nh'\left(0\right)$, so at this endpoint
$\mathcal I\left(q,\xi\right)\ge -nh'\left(0\right)q^2$.

At the other endpoint $R\left(0\right)$ may equal $1$, where
$h$ is unbounded. Fix $\rho>0$ with $\rho R\left(0\right)<1$.
Taking $r=\rho R\left(F\left(x\right)\right)$ and applying
\eqref{hi:tangents} to $\left(F,\nabla F/\rho\right)$ gives
\begin{align*}
 \int_{\R^n}\mathcal I\left(F,\nabla F/\rho\right)\dd x
 &\ge\frac2\rho\int_{E_0}F h\left(\rho R\left(F\right)\right)
                \left|\nabla F\right|\dd x\\
 &\quad-\int_{E_0} F^2 K\left(\rho R\left(F\right)\right)\dd x .
\end{align*}
Both coefficients are bounded on the interval of radii used here,
and $\nabla F=0$ almost everywhere outside $E_0$.

We first estimate the second integral. For $v\ge0$ we claim that
\begin{equation}\label{hi:rank}
 \begin{aligned}
 \int_{E_v}K\left(\rho R\left(F\right)\right)\dd x
 &\le n\omega_n\int_0^{R\left(v\right)}
 K\left(\rho r\right)r^{n-1}\dd r\\
 &=\frac{n\omega_n}{\rho}R\left(v\right)^{n-1}
 h\left(\rho R\left(v\right)\right).
 \end{aligned}
\end{equation}
A level set of positive measure requires some care. In their
weighted Robin problem, Do, Trong and Truong \cite[Section~5.5]{DTT}
distribute the points of such a level set over an interval of
ranks to preserve the distribution. Here we need only an upper
bound. Since $K$ is increasing, we can assign to the whole level
the radius given by the strict superlevel set. To prove this,
for $0<r<R\left(v\right)$ let
\[
 v_*=\inf\left\{a\ge v:\left|E_a\right|\le\omega_n r^n\right\}.
\]
The measure $\left|E_a\right|$ decreases to zero as $a\to\infty$.
Right continuity gives $v_*>v$ and
$\left|E_{v_*}\right|\le\omega_n r^n$, while the limit from below
gives $\left|\left\{F\ge v_*\right\}\right|\ge\omega_n r^n$.
If $F\left(x\right)\ge v_*$, then $R\left(F\left(x\right)\right)\le r$.
Thus
\[
 \left|\left\{x\in E_v:R\left(F\left(x\right)\right)>r\right\}\right|
 \le \left|E_v\right|-\omega_n r^n .
\]
Since $K'=2yh'\ge0$, integrate this inequality against
$\rho K'\left(\rho r\right)\dd r$ from $0$ to $R\left(v\right)$
and add $K\left(0\right)\left|E_v\right|$.
By Tonelli's theorem the left side becomes the integral in
\eqref{hi:rank}. Integration by parts on the right gives
\[
 K\left(0\right)\left|E_v\right|
 +\int_0^{R\left(v\right)}
  \left(\left|E_v\right|-\omega_n r^n\right)\rho K'\left(\rho r\right)\dd r
 =n\omega_n\int_0^{R\left(v\right)}K\left(\rho r\right)r^{n-1}\dd r .
\]
For the last equality in \eqref{hi:rank} we use
\[
 \frac{\mathrm d}{\mathrm dr}\left(r^{n-1}h\left(\rho r\right)\right)
 =\rho r^{n-1}K\left(\rho r\right).
\]
The factor $1/\rho$ in \eqref{hi:rank} therefore agrees with
the factor from scaling the gradient. If $\left|E_v\right|=0$,
both sides of \eqref{hi:rank} vanish.

Using $F^2=\int_0^F 2v\dd v$ and \eqref{hi:rank} now yields
\begin{align*}
 \int_{E_0}F^2K\left(\rho R\left(F\right)\right)\dd x
 &=\int_0^\infty 2v\int_{E_v}K\left(\rho R\left(F\right)\right)\dd x\dd v\\
 &\le\frac{2n\omega_n}{\rho}\int_0^\infty
 v R\left(v\right)^{n-1}h\left(\rho R\left(v\right)\right)\dd v .
\end{align*}
For the first integral, $F\in W^{1,1}\left(\R^n\right)$ by
Cauchy--Schwarz, locality and the finite measure of $E_0$.
The coarea formula \cite[Theorem 3.40]{hi:AFP} gives
\[
 \int_{E_0}F h\left(\rho R\left(F\right)\right)\left|\nabla F\right|\dd x
 =\int_0^\infty v h\left(\rho R\left(v\right)\right)
  \operatorname{Per}\left(E_v\right)\dd v .
\]
Indeed, applying coarea to the truncation
$\min\left\{\max\left\{F-a,0\right\},b-a\right\}$ gives the
weighted formula first for the indicator of any interval
$\left(a,b\right)$ with $0\le a<b$. Equality of the resulting
measures on intervals gives the formula for nonnegative Borel
weights. The integral is finite since $F,\nabla F\in L^2$ and
$h$ is bounded on the chosen interval.

Combining the two estimates, we obtain
\begin{align*}
 &\int_{\R^n}\mathcal I\left(F,\nabla F/\rho\right)\dd x\\
 &\quad\ge\frac2\rho\int_0^\infty v h\left(\rho R\left(v\right)\right)
 \left\{\operatorname{Per}\left(E_v\right)
       -n\omega_n R\left(v\right)^{n-1}\right\}\dd v\ge0
\end{align*}
by the isoperimetric inequality \cite{hi:FMP}.
For $1/2<\rho<1$ the integrand on the left is bounded in absolute
value by a fixed multiple of $F^2+\left|\nabla F\right|^2$.
Dominated convergence as $\rho\uparrow1$ proves the desired
nonnegativity.

If $R\left(0\right)<1$, choose $1<\rho<1/R\left(0\right)$.
Since $F$ is nonzero and square integrable on $\R^n$, its gradient
cannot vanish almost everywhere. On a set of positive measure
both $F$ and $\left|\nabla F\right|$ are positive. Strict increase
of $\Psi$ therefore gives
\[
 \int_{\R^n}\mathcal I\left(F,\nabla F\right)\dd x
 >\int_{\R^n}\mathcal I\left(F,\nabla F/\rho\right)\dd x\ge0 .
\]

Suppose equality holds. We have just proved $R\left(0\right)=1$.
For $1/2<\rho<1$ the weight $h\left(\rho R\left(v\right)\right)$
is bounded below by $h\left(R\left(v\right)/2\right)$, which is
positive when $\left|E_v\right|>0$. Since the left side of the
preceding perimeter estimate tends to zero, the nonnegative
perimeter difference must vanish for almost every such $v>0$.
By equality in the isoperimetric inequality \cite{hi:FMP},
we can choose $v_j\downarrow0$ such that $E_{v_j}$ agrees almost
everywhere with a ball of center $x_j$ and radius $R\left(v_j\right)$.
For $k>j$, inclusion of the two sets gives
\[
 \left|x_j-x_k\right|\le R\left(v_k\right)-R\left(v_j\right),
\]
since otherwise a portion of the smaller ball of positive measure
would lie outside the larger ball. The radii increase to $1$,
so the centers converge to some $x_0$. The union of the balls is
$B_1\left(x_0\right)$, and the countable union of the exceptional
null sets is null. This proves the equality assertion.
\end{proof}

Applying the two energy estimates to the same function gives
the volume bound. To prove necessity in the equality case, we
also need attainment when $\Omega$ is unbounded.

\begin{proof}[Proof of Theorem~\ref{thm:high}]
Suppose $\left|\Omega\right|=\omega_n$.
For $0\ne U\in H_0^2\left(\Omega\right)$ the transform in
Proposition~\ref{hi:upper} has a positivity set of positive measure
contained in $\Omega$ up to a null set. By
Propositions~\ref{hi:upper} and~\ref{hi:lower},
\[
 0\le\int_{\R^n}\mathcal I\left(F,\nabla F\right)\dd x
 \le\int_\Omega\left|\Delta U\right|^2\dd x
 -b\int_\Omega\left|\nabla U\right|^2\dd x .
\]
Taking the infimum gives $\Lambda_1\left(\Omega\right)\ge b$.
For $\left|\Omega\right|=\left|B_R\right|$ apply this result to
$R^{-1}\Omega$ and use the dilation law.

Assume equality and scale again to $\left|\Omega\right|=\omega_n$.
Take a minimizing sequence with
$\int_\Omega\left|\nabla U_j\right|^2\dd x=1$.
The Hessian identity in the proof of Proposition~\ref{hi:upper}
bounds the second derivatives in $L^2$. For any
$v\in H_0^1\left(\Omega\right)$ and measurable $E\subset\Omega$,
H\"older's inequality and the Sobolev inequality \cite{Ziemer} give
\[
 \int_E\left|v\right|^2\dd x
 \le\left|E\right|^{2/n}
 \left(\int_{\R^n}\left|v\right|^{2n/\left(n-2\right)}\dd x
 \right)^{\left(n-2\right)/n}
 \le C_n\left|E\right|^{2/n}\int_\Omega\left|\nabla v\right|^2\dd x ,
\]
where $C_n$ depends only on $n$. With $E=\Omega$ and $v=U_j$
this bounds the sequence in $H^2\left(\R^n\right)$.
Applying it to each $\partial_i U_j\in H_0^1\left(\Omega\right)$
and summing gives
\[
 \int_{\R^n\setminus B_R}\left|\nabla U_j\right|^2\dd x
 \le C_n\left|\Omega\setminus B_R\right|^{2/n}
 \int_\Omega\left|D^2U_j\right|^2\dd x .
\]
The right side tends to zero uniformly in $j$ as $R\to\infty$.
After passing to a subsequence we have weak convergence in $H^2$
to some $U\in H_0^2\left(\Omega\right)$ by weak closure, and
strong convergence in $H^1$ on each ball by Rellich compactness
\cite{Ziemer}. The uniform estimate outside balls gives strong
convergence of the gradients in $L^2\left(\R^n\right)$. Hence
$\int_\Omega\left|\nabla U\right|^2\dd x=1$ and weak lower
semicontinuity gives $\int_\Omega\left|\Delta U\right|^2\dd x\le b$.
Thus $U$ is a minimizer.

The energy of its transform vanishes, so Proposition~\ref{hi:lower}
implies that $\left\{F>0\right\}$ agrees almost everywhere with
a unit ball $B$. Since $F=0$ almost everywhere off $\Omega$ and
$\left|\Omega\right|=\left|B\right|$, the symmetric difference of
$\Omega$ and $B$ has measure zero. In fact $\Omega\subset B$,
since every point of $\Omega$ outside $B$, including a point on
$\partial B$, has a neighborhood in $\Omega$ meeting $B^c$ in a
set of positive measure. It follows that $U\in H_0^2\left(B\right)$
and its quotient equals $\Lambda_1\left(B\right)$. By simplicity
and positivity of the first ball mode
\cite[Theorem~6.1, $\kappa=0$]{DNT}, $U$ agrees with a nonzero
multiple of $u$ translated to the center of $B$.

To pass from equality almost everywhere to the assertion about
capacity, we apply our trace argument from \cite[Section~5.3]{DSZ}.
For an open set $D$ the clamped trace criterion \cite[Theorem 5]{HW}
states that $H_0^2\left(D\right)$ consists of the functions in
$H^2\left(\R^n\right)$ whose value vanishes $C_{2,2}$-quasi-everywhere
on $D^c$ and whose first derivatives vanish $C_{1,2}$-quasi-everywhere
there. Here quasi-everywhere means outside a set of zero indicated
capacity. The traces are taken in the quasicontinuous representatives,
which are continuous off open sets of arbitrarily small capacity
and unique up to sets of zero capacity \cite{AH}. The continuous
ball mode is nonzero at every point of $B$, whereas its value trace
vanishes $C_{2,2}$-quasi-everywhere on $B\setminus\Omega$.
Hence $C_{2,2}\left(B\setminus\Omega\right)=0$. Conversely a set of
zero $C_{2,2}$ capacity also has zero $C_{1,2}$ capacity and measure
zero \cite{AH}. Deleting such a relatively closed set from $B$
therefore preserves both the clamped space and the volume.
\end{proof}

\section{Uniform radial inequalities}\label{sec:signs}

The second inequality in \eqref{hi:ineq} involves the integral
defining $s$, whereas the first involves only logarithmic derivatives
of $p$ and derivatives of $G$. The first factor of the Bessel
product for $p$ is $1-r^2$. Its logarithmic derivative is singular
at $r=1$, while the remaining factors are nonzero there. We
separate this factor before estimating the two inequalities in
terms of the same parameters. Put
\[
 x=r^2,\qquad T=\frac{1-x}{2},\qquad
 \lambda_i=\frac{j_{\nu,i}^2}{b},\qquad
 z_i=\frac{2x}{\lambda_i-x},\qquad
 \beta_i=\frac{z_i}{z_1}=\frac{1-x}{\lambda_i-x}.
\]
Thus $\lambda_1=\beta_1=1$ and $z_1=x/T$.
For $i\ge2$ one has $0<\beta_i<1$. Define
\[
 a=\sum_{i\ge2}\beta_i,\qquad
 \gamma=\frac1a\sum_{i\ge2}\beta_i^2,\qquad
 \sigma=\frac{\left(\nu+1\right)T}{a}-1 .
\]
The sums converge locally uniformly together with their derivatives
by the asymptotics of the Bessel zeros \cite[Section 10.21]{DLMF}.
Logarithmic differentiation of the product for $p$ gives
\begin{equation}\label{hi:sum}
 \begin{aligned}
 w&=1+rA=\sum_{i\ge1}z_i=\left(1+a\right)z_1,\\
 \dot w&=2w+\sum_{i\ge1}z_i^2
        =2w+\left(1+a\gamma\right)z_1^2
        =w^2-\left(m+1\right)w+bx .
 \end{aligned}
\end{equation}
The first expression for $\dot w$ follows from
$\dot z_i=2z_i+z_i^2$, and the last follows from the equation for $A$.
In particular, $m=2a\left(1+\sigma\right)/T-3$, so the four
numbers $a,T,\gamma,\sigma$ determine all quantities in
\eqref{hi:sum}.

We first estimate these parameters and the integral in $s$.
The relation between $\sigma$ and $\gamma$ will be important
when the first factor of the product dominates the others.

\begin{lemma}\label{hi:mom}
For $0<r<1$ one has
\begin{align*}
 &0<T<\tfrac12,\qquad T<a/12,\qquad
 0<\gamma<\min\left\{a/9,3/8\right\},\\
 &\gamma<\sigma<1,\qquad \gamma\sigma<T,\qquad \sigma<\gamma+aT,\\
 &\frac1{1+z_1\left(1+a\gamma\right)\frac{12+a}{12+5a+a^2}}
 \le t\le\frac1{1+z_1\left(1+a\gamma\right)/\left(1+a\right)} .
\end{align*}
\end{lemma}

\begin{proof}
We begin with two sums at the first zero. For brevity in this
proof let $d_0=\nu+1=\left(n+2\right)/2\ge24$. Write
\[
 H\left(x\right)=\frac{p\left(\sqrt x\right)}{\sqrt x}
 =\left(1-x\right)H_2\left(x\right).
\]
Here $H_2$ is a nonzero constant times the product over $i\ge2$.
Primes on $H,H_2$ denote derivatives in $x$. Substituting
$p\left(r\right)=rH\left(r^2\right)$ in the equation for $p$
gives $4xH''+4d_0H'+bH=0$. At $x=1$ this equation and its
derivative give
\[
 H''\left(1\right)=-d_0 H'\left(1\right),\qquad
 H'''\left(1\right)=\left(d_0\left(d_0+1\right)-b/4\right)H'\left(1\right).
\]
Since $H^{\left(j\right)}\left(1\right)
=-jH_2^{\left(j-1\right)}\left(1\right)$ for $j\ge1$,
the first two logarithmic derivatives yield
\begin{equation}\label{hi:endmom}
 \begin{aligned}
 \sum_{i\ge2}\frac2{\lambda_i-1}
 &=-2\frac{H_2'\left(1\right)}{H_2\left(1\right)}=d_0,\\
 \sum_{i\ge2}\frac4{\left(\lambda_i-1\right)^2}
 &=-4\left(\log H_2\right)''\left(1\right)
 =\frac{b-d_0\left(d_0+4\right)}3>0 .
 \end{aligned}
\end{equation}
The first sum in \eqref{hi:endmom} is Calogero's identity
\cite{Calogero,BJPS} at the first positive zero.

Since $2T=1-x$, subtraction of the series at $x$ from the first
sum in \eqref{hi:endmom} gives
\[
 a\sigma=d_0T-a
 =\sum_{i\ge2}\frac{\beta_i^2}{1-\beta_i}
 >\sum_{i\ge2}\beta_i^2=a\gamma .
\]
At the other endpoint the differential equation gives
$-2H'\left(0\right)/H\left(0\right)=b/\left(2d_0\right)$.
Hence
\[
 \frac aT=\sum_{i\ge2}\frac2{\lambda_i-x}
 >\frac b{2d_0}-2>\frac{d_0}2\ge12 .
\]
The second strict inequality follows from positivity of the second
sum in \eqref{hi:endmom}. We obtain $\sigma<1$ and $T<a/12$.

To estimate $\gamma/a$, let
$S_j\left(x\right)=\sum_{i\ge2}\left(\lambda_i-x\right)^{-j}$
for $j=1,2,3$. The sequences with terms
$\left(\lambda_i-x\right)^{-1/2}$ and
$\left(\lambda_i-x\right)^{-3/2}$ are not proportional, since
the $\lambda_i$ are distinct. Strict Cauchy--Schwarz gives
\[
 \frac{\mathrm d}{\mathrm dx}\frac{\gamma}{a}
 =\frac{\mathrm d}{\mathrm dx}\frac{S_2}{S_1^2}
 =\frac{2\left(S_1S_3-S_2^2\right)}{S_1^3}>0 .
\]
It remains to bound $b$ in \eqref{hi:endmom}.
The first Dirichlet eigenvalue of the unit ball in dimension
$n+2=2d_0$ is $j_{\nu,1}^2=b$ \cite{AL}.
Using $\left(1-r^2\right)^3$ as a trial function gives
\begin{align*}
 b&\le
 \frac{36\int_0^1 r^{2d_0+1}\left(1-r^2\right)^4\dd r}
 {\int_0^1 r^{2d_0-1}\left(1-r^2\right)^6\dd r}\\
 &=36\frac{4!\,d_0\left(d_0+6\right)}{6!}
 =\frac65d_0\left(d_0+6\right).
\end{align*}
For the second line, substitute $v=r^2$ and integrate by parts
using the identity
\[
 \int_0^1 v^{q-1}\left(1-v\right)^k\dd v
 =\frac{k!}{q\left(q+1\right)\cdots\left(q+k\right)}
 \qquad\left(q>0,\ k=0,1,2,\ldots\right).
\]
The sums $S_j$ extend continuously to $x=1$ by
\eqref{hi:endmom} and $\lambda_2>1$. By strict monotonicity and
the bound for $b$,
\[
 \frac{\gamma}{a}<\frac{S_2\left(1\right)}{S_1\left(1\right)^2}
 =\frac{b-d_0\left(d_0+4\right)}{3d_0^2}
 \le\frac{d_0+16}{15d_0}\le\frac19 .
\]
The last inequality is an equality at $d_0=24$. The strict
inequality at the first step thus gives $\gamma<a/9$ even
when $n=46$.

The remaining restrictions follow from a third moment identity.
Differentiate the two expressions for $\dot w$ in \eqref{hi:sum}
to obtain
\begin{align*}
 \ddot w
 &=2\dot w+4\sum_{i\ge1} z_i^2+2\sum_{i\ge1} z_i^3\\
 &=\left(2w-m+1\right)\dot w+2w\left(m+1-w\right).
\end{align*}
Substitution of $\dot w=2w+\sum_{i\ge1}z_i^2$ gives
\[
 \sum_{i\ge1} z_i^3
 =w^2+\left(w-\frac{m+5}2\right)\sum_{i\ge1}z_i^2 .
\]
Divide by $z_1^2$ and use $1/T=z_1+2$. The result is
\[
 z_1\left(1+\sum_{i\ge2}\beta_i^3\right)
 =\left(1+a\right)^2+
 \left(z_1-2a-1-\frac{a\sigma}{T}\right)\left(1+a\gamma\right).
\]
Canceling $z_1$ and collecting terms gives
\begin{equation}\label{hi:third}
 a^2=\frac{a\left(\sigma-\gamma\right)}{T}
     +\left(2a+3\right)a\gamma
     +\frac{a^2\gamma\sigma}{T}+z_1\sum_{i\ge2}\beta_i^3 .
\end{equation}
All four terms are positive. The first and third show that
$\sigma<\gamma+aT$ and $\gamma\sigma<T$, respectively.
The second and third together, with $\sigma>\gamma$ and
$T<1/2$, give $2\gamma+2\gamma^2<1$. Therefore
$\gamma<\left(\sqrt3-1\right)/2<3/8$.

It remains to bound the integral in $s$. For $0\le v\le1$ set
\[
 Q\left(v\right)=\prod_{i\ge1}\left(1-\beta_i v\right),
 \qquad I=\int_0^1 Q\left(v\right)\dd v .
\]
In the integral for $u$ change first to the squared radial variable
and then to $x+\left(1-x\right)v$. The product for $H$ gives
\[
 \frac sr=\frac{\int_x^1 H\left(q\right)\dd q}{2xH\left(x\right)}
 =\frac{1-x}{2x}\int_0^1
 \frac{H\left(x+\left(1-x\right)v\right)}{H\left(x\right)}\dd v
 =\frac I{z_1}.
\]
In particular $1/t=r/s-rA=z_1/I-w+1$.
For each $i\ge1$ define
\[
 \theta_i=\frac{\beta_i}I\int_0^1 v
 \prod_{j\ne i}\left(1-\beta_jv\right)\dd v .
\]
The product and its derivative converge uniformly on $\left[0,1\right]$
since $\sum_{i\ge1}\beta_i=1+a$.
Integrating $-vQ'\left(v\right)$ by parts, with $Q\left(1\right)=0$,
gives $\sum_{i\ge1}\theta_i=1$. Also
\[
 -Q'\left(v\right)=\left(1+a\right)Q\left(v\right)
 +\sum_{i\ge1}\beta_i^2v\prod_{j\ne i}\left(1-\beta_jv\right).
\]
Integration from zero to one therefore gives
\[
 \frac{1/t-1}{z_1}=\frac1I-1-a=\sum_{i\ge1}\beta_i\theta_i .
\]

For $\beta_i\ge\beta_j$ the product omitting factor $i$ is
at least as large as the product omitting factor $j$. Hence
$\theta_i/\beta_i\ge\theta_j/\beta_j$, and
\begin{align*}
 &\left(1+a\right)\sum_{i\ge1}\beta_i\theta_i-\left(1+a\gamma\right)\\
 &\qquad=\frac12\sum_{i,j\ge1}\beta_i\beta_j
 \left(\beta_i-\beta_j\right)
 \left(\frac{\theta_i}{\beta_i}-\frac{\theta_j}{\beta_j}\right)\ge0 .
\end{align*}
The double sum converges absolutely because
$\theta_i/\beta_i\le\theta_1$. This last bound also gives
$\sum_{i\ge1}\beta_i\theta_i\le\left(1+a\gamma\right)\theta_1$.

To estimate $\theta_1$, remove the factor $1-v$ and write
$Q_2\left(v\right)=\prod_{i\ge2}\left(1-\beta_i v\right)$.
The logarithmic derivative of $e^{av}Q_2\left(v\right)$ is
$a-\sum_{i\ge2}\beta_i/\left(1-\beta_i v\right)\le0$.
Thus for $0\le u<v\le1$ one has
$Q_2\left(v\right)e^{-au}\le Q_2\left(u\right)e^{-av}$.
Multiplying by $v-u$, integrating over the triangle and interchanging
$u$ and $v$ in the second term gives
\[
 \int_0^1\int_0^1 \left(v-u\right)Q_2\left(v\right)e^{-au}\dd u\dd v\le0 .
\]
After division by the product of the integrals of the two weights,
this says that the mean of $v$ with density proportional to $Q_2$
is at most the mean with density proportional to $e^{-av}$.
Applying the increasing function $q\mapsto q/\left(1-q\right)$
to the two means gives
\begin{align*}
 \theta_1&=\frac{\int_0^1 vQ_2\left(v\right)\dd v}
 {\int_0^1\left(1-v\right)Q_2\left(v\right)\dd v}
 \le\frac{\int_0^1 ve^{-av}\dd v}
 {\int_0^1\left(1-v\right)e^{-av}\dd v}\\
 &=\frac{1-\left(1+a\right)e^{-a}}{a-1+e^{-a}}
 \le\frac{12+a}{12+5a+a^2}.
\end{align*}
After multiplication by the positive denominators and by $e^a$,
the last inequality follows from
\[
 6\left(a-4\right)e^a+a^3+6a^2+18a+24
 =6\sum_{j\ge5}\frac{\left(j-4\right)a^j}{j!}>0 .
\]
The two bounds on $\sum_{i\ge1}\beta_i\theta_i$ give the asserted
interval for $t$.
\end{proof}

We turn to the two inequalities of Lemma~\ref{hi:signs}. We
shall first prove the differential inequality. For the determinant,
we separate the term that can change sign near the boundary and
use the third moment to estimate it together with a positive
multiple of $T$.

For the rest of the section put
\[
 k=\frac{mT}{8},\qquad v=\frac8m,\qquad
 c=\frac ak,\qquad W=1+a,\qquad \mu=a\gamma .
\]
Thus $T=vk$. Since $a\left(1+\sigma\right)=4k+3T/2$
and $0<\sigma<1$, we have
\begin{equation}\label{hi:ranges}
 0<v\le\frac8{45}<\frac9{50},\qquad
 2<c=\frac{4+3v/2}{1+\sigma}<\frac{64}{15}.
\end{equation}
The integral that defines $t$ occurs only through
\[
 q=\frac{1/t-1}{z_1}=\frac1I-1-a.
\]
By Lemma~\ref{hi:mom} and the estimate for $\theta_1$ in its proof,
\begin{equation}\label{hi:qrange}
 \frac{1+\mu}{W}\le q\le\frac{1+\mu}{D_{\min}},\qquad
 D_{\min}=\max\left\{\frac{a^2+5a+12}{a+12},a-1\right\}.
\end{equation}
Indeed, for $a>1$ the exponential bound for $\theta_1$ is less
than $1/\left(a-1\right)$. The difference of the first entry in
the maximum and the second is $6\left(4-a\right)/\left(a+12\right)$. We also have $0<q<1$ since
$q=\sum_{i\ge1}\beta_i\theta_i$, with all weights positive,
$\sum_{i\ge1}\theta_i=1$ and $\beta_i<1$ for $i\ge2$.
In particular $0<t<1$.

To separate the singular part of $L$ from its bounded part, define
\begin{align*}
 \ell&=rL=\left(1-2G\right)w+1+mG+\dot G,\qquad
 d=r^2D=\dot w-w+1+mG,\\
 J&=\frac{d+\ell-\dot\ell}{2},\qquad
 Y=J+\left(w-1\right)\ell .
\end{align*}
Since $\dot\ell=\ell+r^2L'$, we have
$J=r^2\left(D-L'\right)/2$. We use
\[
 \xi=\frac1{1+k},\qquad \rho=1-\xi,\qquad
 X=4k,\qquad \delta=X-a,\qquad Z=1-\xi^2+\xi\delta .
\]
In particular, $\xi=4/\left(X+4\right)$ and
$Z=\rho\left(6-c-\rho\right)>0$ by \eqref{hi:ranges}.
Define
\begin{align*}
 P&=1+mG=1+\frac{16}3\rho,\qquad
 H=\frac{4W\xi+2\xi^2}3,\\
 M&=\frac{2W\xi+16\xi-15\xi^2}3,\qquad
 N_0=\frac{2\xi}3\left(\mu+Z\right).
\end{align*}
We have $G=2T\xi/3$, $\dot G=-2x\xi^2/3$ and
$\ddot G=\left(2+2x\xi/v\right)\dot G$. Hence
\begin{equation}\label{hi:split}
 \ell=w+P-xH,\qquad
 J=P+xM+xz_1N_0,\qquad
 \frac Yw=w+x\kappa+2T\lambda ,
\end{equation}
where
\[
 \kappa=P-1-H+\frac{N_0}W,\qquad
 \lambda=P-1+\frac{H+M}{2W}.
\]
For the middle identity, substitute
$\dot\ell=\left(1-2G\right)\dot w+\left(m-2w\right)\dot G+\ddot G$
in $2J=d+\ell-\dot\ell$ and use $w=Wz_1$,
$\dot w=2w+\left(1+\mu\right)z_1^2$.
For the last one, use $J-\ell=-w+x\left(H+M\right)+xz_1N_0$
and $x+2T=1$. Since $H\le2W$ and $w=xW/T>2xW$,
we have $\ell>0$ and $Y/w\ge w-xH>0$.
Thus $L>0$ and $y=Y/\left(r\ell\right)>0$.

The following estimate will give the first inequality in
\eqref{hi:ineq} by logarithmic differentiation.
\begin{lemma}\label{hi:radialder}
For $0<r<1$ one has
\[
 N:=\dot Y\ell-Y\left(\dot\ell+\ell+d\right)>0.
\]
\end{lemma}

\begin{proof}
To prove $N>0$, we first cancel the terms of highest order in $w$.
Expanding the definition of $Y$ and using \eqref{hi:sum}, we have
\[
 Y=\left(1-G\right)w^2+Gbx
 +\frac{4w-m-1}{2}\dot G-\frac12\ddot G .
\]
Write $H_1=\dot\ell-\ell+d$. Then
\[
 N=\left(w\ell-Y\right)H_1+\ell\left(\dot Y-2Y-wH_1\right).
\]
In differentiating $Y$, the term $Gbx$ contributes only $bx\dot G$
to $\dot Y-2Y$. Substitution of $bx=\dot w-w^2+\left(m+1\right)w$
now gives
\begin{align*}
 2\left(w\ell-Y\right)
 &=2\left(1-G\right)w-2G\dot w
   +\left(m+1-2w\right)\dot G+\ddot G,\\
 H_1&=2\left(1-G\right)\left(\dot w-w\right)
   +\left(m-2w-1\right)\dot G+\ddot G,\\
 2\left(\dot Y-2Y-wH_1\right)
 &=2\left(3\dot w-2w+m+1\right)\dot G\\
 &\quad+\left(2w-m+1\right)\ddot G-\dddot G .
\end{align*}
Put $\eta=1+k$ and $V=1+\mu$.
Since $G=2T/\left(3\eta\right)$ and $\dot k=-x/v$, we have
\begin{align*}
 \dot G&=-\frac{2x}{3\eta^2},\qquad
 \ddot G=\left(2+\frac{2x}{v\eta}\right)\dot G,\\
 \dddot G&=\left(4+\frac{12x}{v\eta}
                    +\frac{6x^2}{v^2\eta^2}\right)\dot G .
\end{align*}
With $w=Wx/T$ and $\dot w=2w+Vx^2/T^2$, the four factors in
the expression for $N$ become
\begingroup\small
\begin{align*}
 \frac{3\eta^3T}{x}\left(w\ell-Y\right)
  &=\left(3\eta-6T\right)\eta^2 W-2\eta^2xV\\
  &\quad-\eta\left(8k+3T-2xW\right)-2kx,\\
 \frac{3\eta^3T^2}{2x}H_1
  &=\left(3\eta-2T\right)\eta^2\left(TW+xV\right)\\
  &\quad-\eta T\left(8k+T-2xW\right)-2kxT,\\
 3\eta^2T\ell
  &=\left(3\eta-4T\right)\eta xW+T\left(\left(3\eta+16k\right)\eta-2x\right),\\
 \frac{3\eta^4T^2}{2x^2}\left(\dot Y-2Y-wH_1\right)
  &=-3\eta^2\left(2TW+xV\right)\\
  &\quad-k\eta\left(2xW-8k-5T\right)+3k^2x .
\end{align*}
\endgroup
The terms of lowest degree in $k$ require the relation between
$\sigma$ and $\gamma$. Indeed,
\[
 a\left(1+\gamma+aT\right)-4k-\frac32T
 =a\left(\gamma+aT-\sigma\right)>0
\]
by Lemma~\ref{hi:mom}. We separate this positive term and write
\[
 \frac{9\eta^6T^3}{2x^2}N
 =6\eta^2\left(a\left(1+\gamma+aT\right)-4k-\frac32T\right)
 +\sum_{i=1}^9 R_i k^i .
\]
Multiplying the first two right-hand sides above and adding
the product of the last two, then subtracting the displayed multiple
of $a\left(1+\gamma+aT\right)-4k-3T/2$ and using $T=vk$,
$x=1-2vk$, gives
\begin{align*}
 R_1&=-12c\gamma,\\
 R_2&=6-57v-18v^2+18c\left(1-v\right)
       -12c\gamma\left(5-v\right)+6c^2\gamma\left(1-\gamma\right),\\
 R_9&=c^2v\left(3-2v\right)
 \left(3-6v-2\gamma\left(3-8v\right)-8\gamma^2v\right).
\end{align*}
For $3\le i\le8$ the following two arrays give the coefficients
of $R_i$ in the six monomials indicated in the first rows.
\begingroup\small
\setlength{\arraycolsep}{3pt}
\[
\begin{array}{c|rrr}
 i&1&c&c^2\\ \hline
 3&42-210v+27v^2+27v^3&108-145v-18v^2&-6+v\\
 4&75-143v+359v^2+102v^3&222-533v-66v^2+12v^3&-18+58v-20v^2\\
 5&48+61v+463v^2+75v^3&201-821v+78v^2+60v^3&-18+185v-136v^2+12v^3\\
 6&9+44v+169v^2+4v^3&78-541v+262v^2+44v^3&-6+236v-296v^2+64v^3\\
 7&-9v+12v^2-4v^3&9-126v+148v^2-12v^3&153v-288v^2+104v^3\\
 8&0&12v^2-8v^3&54v-132v^2+64v^3
\end{array}
\]
\[
\begin{array}{c|rrr}
 i&c\gamma&c^2\gamma&c^2\gamma^2\\ \hline
 3&-123+78v-12v^2&42-32v&-30+28v\\
 4&-114+172v-4v^2+24v^3&117-198v+48v^2&-60+136v-40v^2\\
 5&-30+152v+80v^2+80v^3&168-486v+268v^2-16v^3&-60+264v-184v^2+16v^3\\
 6&18+22v+136v^2+88v^3&132-608v+576v^2-80v^3&-30+256v-336v^2+64v^3\\
 7&9-42v+76v^2+32v^3&54-408v+600v^2-144v^3&-6+124v-304v^2+96v^3\\
 8&-18v+12v^2&9-138v+304v^2-112v^3&24v-136v^2+64v^3
\end{array}
\]
\endgroup

We estimate the first three terms together. Using $v\le9/50$
and $\gamma\le3/8$ gives
\[
 \frac{R_3}{c}\ge81-6c+\gamma\left(26c-123\right)>30 ,
\]
since $42-32v+\gamma\left(28v-30\right)\ge26$ and
$2\le c\le43/10$. Also $R_2\ge14c-5-60c\gamma$.
Thus $\gamma\le ck/9$ yields
\[
 \sum_{i=1}^3 R_i k^i
 \ge\left(14c-5-\frac43c^2\right)k^2
   +c\left(30-\frac{20}{3}c\right)k^3>0 .
\]
For $i=4,5,6$ the last two columns of the second array, after
the common factor $c^2\gamma$ is removed, have sums bounded below
by $58$, $57$ and $0$, respectively. For example,
$168-486v+v^2\left(268-16v\right)-60\gamma\ge57$.
Since $185-136v\ge160$ and $236-296v\ge182$, we obtain
\begin{align*}
 \frac{R_4}{c}&\ge123-18c+\gamma\left(58c-114\right)>0,\\
 \frac{R_5}{c}&\ge201-18c+\left(160c-821\right)v
                  +\gamma\left(57c-30\right)>0,\\
 \frac{R_6}{c}&\ge78-6c+\left(182c-541\right)v>0 .
\end{align*}
In the last two lines the lower bounds are affine in each of
$v$ and $c$ separately, so it suffices to substitute $v=0,9/50$
and $c=2,43/10$.

For $i=7$ the same two columns give a lower bound of
$54-408v-6\gamma\ge-128v$ after division by $c^2\gamma$.
For $i=8$ we use $24-136v+64v^2>0$ and
\[
 9-138v+304v^2-112v^3
 \ge\left(3-15v\right)^2-48v .
\]
As $153-288v\ge101$ and $54-132v\ge30$, it follows that
\begin{align*}
 R_7&\ge-9v+c\left(9-126v\right)+c^2v\left(101-128\gamma\right)
      \ge c\left(9-25v\right)>0,\\
 R_8&\ge-18cv\gamma+c^2v\left(30-48\gamma\right)>0 .
\end{align*}
Finally, the last factor of $R_9$ decreases with $\gamma$ and
is at least $3/4-9v/8>0$. This proves $N>0$.
\end{proof}

We next split the determinant into a term proportional to
$x\left(1-t\right)$ and terms proportional to $t$.
The identity $T\left(1-t\right)=xqt$ will allow us to combine
two of these terms before estimating their signs. Write
\begin{align*}
 d_1&=P-H-\frac{N_0}q,\qquad d_2=2qP-H-M,\\
 \beta&=\frac{8\rho\xi W}{9P},\qquad \omega=\frac{2\xi}{3P},\\
 c_0&=\kappa-2d_1-\beta\left(2-\frac{\xi}{q}\right)^2 .
\end{align*}
For the terms proportional to $t$ put
\begin{align*}
 U&=\frac{4\beta}{1-\omega/2},\qquad
 K=\max\left\{0,\frac{\kappa}{W}+\omega\right\},
 \qquad S=\max\left\{d_1^2,d_2^2\right\},\\
 L_0&=\kappa-2d_2-4\beta,\\
 \mathcal A&=L_0+q\left(2\lambda-\frac SW-UK\right),\\
 \mathcal B&=L_0+2q\lambda+\lambda-\frac{S}{2W}
          -U\left(\frac{q\lambda}W+\frac K2\right),\\
 \mathcal C&=\lambda\left(1-\frac{U}{2W}\right).
\end{align*}
To see why these quantities arise, let
\[
 \mathcal D=Y-\left(\ell-tJ\right)^2
 -\frac{Y}{4E}\left(2G+t\dot G\right)^2 .
\]
By \eqref{hi:split} and $1-t=tqz_1$,
\[
 \ell-tJ=w+x\left[\left(1-t\right)d_1+td_2\right].
\]
The square of the expression in brackets is at most $S$. Also
$mE=P\left(1-T\omega\right)$, so
\begin{align*}
 \frac{Y}{4wE}\left(2G+t\dot G\right)^2
 &=\beta\left[x+T\frac{x\left(\kappa/W+\omega\right)+2T\lambda/W}
                                {1-T\omega}\right]
 \left(2-\left(1-t\right)\frac{\xi}q\right)^2\\
 &\le x\beta\left[\left(1-t\right)\left(2-\frac{\xi}{q}\right)^2+4t\right]
     +TU\left(xK+\frac{2T\lambda}W\right).
\end{align*}
For the first term we used convexity of the square. For the
second, the square is at most $4$ since
$\xi/q\le W\xi<4$ by $a\le4k+3T/2$ and $T<1/2$.
Also $0<\omega<2/3$, so $1-T\omega>1-\omega/2>0$.
Using $x^2/w=xT/W$ and $T/t=xq+T$, we obtain
\begin{align*}
 \frac{\mathcal D/w-x\left(1-t\right)c_0}{t}
 &\ge xL_0+\left(xq+T\right)
 \left[2\lambda-\frac{xS}W-U\left(xK+\frac{2T\lambda}W\right)\right]\\
 &=x^2\mathcal A+2Tx\mathcal B+4T^2\mathcal C .
\end{align*}
In the last line we used $x+2T=1$. Thus
\begin{equation}\label{hi:detlower}
 \frac{\mathcal D}{w}\ge
 x\left(1-t\right)\left(c_0+\frac Tq\mathcal A\right)
 +2Tt\left(x\mathcal B+2T\mathcal C\right).
\end{equation}
The next lemma gives the part of $\mathcal A$ needed to control
$c_0$ and proves positivity of the last two terms.
\begin{lemma}\label{hi:abc}
For $0<r<1$ one has
\[
 \mathcal A\ge2+\frac32\rho,\qquad
 \mathcal B>0,\qquad \mathcal C>0 .
\]
\end{lemma}
\begin{proof}
We first establish the auxiliary estimates
\begin{equation}\label{hi:auxdet}
 \frac UW\le\frac13,\qquad UK\le\rho,\qquad d_1^2\le W .
\end{equation}
For the first one, observe that
\[
 \frac UW=\frac{32\rho\xi}{3\left(2+17\rho\right)},\qquad
 32\rho^2-15\rho+2>0 .
\]
To prove the other two, put
$V=W\xi=1+\left(c-1\right)\rho$. Then
\[
 H=\frac{4V+2\xi^2}{3},\qquad
 N_0=\frac{2\xi}{3}\left(\mu+Z\right).
\]
Since $1+\rho\le V\le P$ and $0<Z\le4\rho$, we have
\[
 H\ge2+\frac23\rho^2,\quad
 W\omega=\frac{2V}{3P}\le\frac23,\quad
 \frac{N_0}{W}\le\frac{2\xi}{3}
 \left(\frac38+4\rho\xi\right)\le\frac{11\xi}{12}.
\]
Consequently,
\begin{align*}
 &3\left(2+17\rho\right)-32\xi\left(\kappa+W\omega\right)\\
 &\qquad\ge\frac{58-311\rho+488\rho^2-64\rho^3}{3}
 \ge\frac{58-311\rho+424\rho^2}{3}>0 .
\end{align*}
The final quadratic has negative discriminant. This proves $UK\le\rho$.

For the upper bound on $d_1$, use $q\le1$ to obtain
\[
 d_1\le P-H-\frac{2\xi}{3}Z .
\]
The right-hand side decreases with $c$ for fixed $\rho$, whereas
$W$ increases. At $c=2$, substitution of $\rho=k/\left(1+k\right)$ gives
\begin{align*}
 &\frac{9\left(1+k\right)^6}{2k}
 \left[W-\left(P-H-\frac{2\xi}{3}Z\right)^2\right]\\
 &\qquad=9k^6-2k^5-3k^4+146k^3+273k^2+166k+33>0 .
\end{align*}
Indeed, $2k^5+3k^4\le5k^3$ for $k\le1$ and
$2k^5+3k^4\le5k^6$ for $k\ge1$. Thus $d_1\le\sqrt W$.

For the lower bound, $q\ge\left(1+a\gamma\right)/W$ gives
\[
 d_1\ge P-H-\frac{2V}{3}\frac{a\gamma+Z}{1+a\gamma}.
\]
We claim that the right-hand side is at least $-1-4c\rho/9$.
Since $a=ck$, it suffices to prove
\[
 \Phi\left(\gamma\right)=
 \frac{3}{\rho}\left[
 \left(1+a\gamma\right)
 \left(P-H+1+\frac{4c\rho}{9}\right)
 -\frac{2V}{3}\left(a\gamma+Z\right)\right]>0 .
\]
This expression is affine in $\gamma$. At $\gamma=0$, writing
$\epsilon=c-4\in\left[-2,1/2\right]$, we find
\[
 \Phi\left(0\right)=
 \frac{10}{3}+6\xi^2+2\rho\epsilon^2+
 \left(2\rho^2+2\rho-\frac23\right)\epsilon .
\]
For $\epsilon\ge0$ the last term is at least $-1/3$.
For $\epsilon<0$ the last two terms are at least
$2\rho\epsilon^2+4\rho\epsilon\ge-2\rho$.

At $\gamma=3/8$, collecting powers of $c$ gives
\begin{align*}
 \xi\Phi\left(3/8\right)
 &=\rho\left(\frac14-2\rho\right)c^2
 +\left(-2\rho^3+\frac{61}4\rho^2-\frac{43}{12}\rho
             -\frac{17}{12}\right)c\\
 &\quad+2\rho^3-14\rho^2+12 .
\end{align*}
For $\rho\ge1/8$ this quadratic is concave in $c$.
For $\rho<1/8$ it decreases on $\left[2,9/2\right]$, since its
derivative is at most $9/32+61/256-17/12<0$. At $c=2$ and
$c=9/2$, respectively, its values are
\[
 \frac{55-37\rho+51\rho^2-12\rho^3}{6},
 \qquad
 \frac{90-177\rho+226\rho^2-112\rho^3}{16}.
\]
Both are positive, since
$90-177\rho+114\rho^2>0$. This proves the claim.
Finally,
\[
 W-\left(1+\frac{4c\rho}{9}\right)^2
 =\frac{c\rho}{81\xi}\left(9+72\rho-16c\rho\xi\right)>0
\]
by $c\le9/2$. This completes the proof of \eqref{hi:auxdet}.

We next prove that $\mathcal A\ge 2+3\rho/2$. For this purpose put
\begin{align*}
 R&=H+M,\qquad
 D_*=2\left(P+1\right)+1+\rho-\frac RW,\\
 V_*&=P-1+H+2M-4\beta-2-\frac32\rho .
\end{align*}
By \eqref{hi:ranges}, $15a/16\le X\le2a$, and $D_*>0$ since
$R=3+\left(2c+4/3\right)\rho-13\rho^2/3\le3W$.
It follows from \eqref{hi:auxdet} and the definition of $\mathcal A$ that
\begin{equation}\label{hi:Alower}
 \mathcal A-2-\frac32\rho
 \ge V_*-qD_*+\frac{N_0}{W}
 -\frac qW\max\left\{0,\left(R-2Pq\right)^2-W\right\}.
\end{equation}
We first show that $qD_*\le V_*$. We then estimate the last
term when the square exceeds $W$.

Two upper bounds for $1+a\gamma$ will be useful. The third moment
identity \eqref{hi:third} and $\gamma<\sigma$, $T<1/2$ give
$2\gamma^2+\left(2+3/a\right)\gamma<1$. At $\gamma=3a/\left(8W\right)$
the left side exceeds or equals one, the difference being
$\left(a-2\right)^2/\left(32W^2\right)$. Also, the same identity gives
\begin{align*}
 W^2-\left(1+2X\right)\left(1+a\gamma\right)
 &=3T\left(1+a\gamma\right)\\
 &\quad+x\left[a^2-\left(2a+3\right)a\gamma
              +2\sum_{i\ge2}\beta_i^3\right]>0 .
\end{align*}
Hence, with $F=a^2+5a+12$,
\[
 q\le\min\left\{Q_1,Q_2\right\},\qquad
 Q_1=\frac{12+a}{F}\left(1+\frac{3a^2}{8W}\right),\qquad
 Q_2=\frac{12+a}{F}\frac{W^2}{1+2X}.
\]
For fixed $a$, we use the first bound when $X\le5a/4$ and the second
when $X\ge5a/4$. In the following computations
$\xi=4/\left(X+4\right)$ and $P=\left(19X+12\right)/\left(3X+12\right)$.

For $7a/8\le X\le5a/4$, consider the cubic
\[
 F_1\left(X\right)=12W^2\left(X+4\right)^2
 \left(19X+12\right)F\left(V_*-Q_1D_*\right).
\]
The leading coefficient is negative and the second derivative
is negative at the left endpoint. In fact,
\begin{align*}
 \frac16 F_1'''&=-19W\left(53a^3+968a^2+2226a+2136\right),\\
 -4F_1''\left(7a/8\right)
 &=5787a^5+266787a^4+1203766a^3\\
 &\quad+1926870a^2+1500968a+356352 .
\end{align*}
Thus $F_1$ is concave on the interval. At the endpoints we find
\begin{align*}
 \frac{512}{a}F_1\left(7a/8\right)
 &=407239a^6+4363919a^5+16700206a^4\\
 &\quad+63201838a^3+106734024a^2+74995712a+18407424,\\
 \frac{64}{a}F_1\left(5a/4\right)
 &=66125a^6+69805a^5-790174a^4\\
 &\quad+4068506a^3+10369176a^2+7421440a+1517568 .
\end{align*}
The negative term in the second expression is dominated by $4068506a^3$
for $a\le5$ and by $66125a^6$ for $a\ge5$.

For $X\ge5a/4$, let
\[
 F_2\left(X\right)=6\left(X+4\right)^2\left(2X+1\right)
 \left(19X+12\right)F\left(V_*-Q_2D_*\right).
\]
This quartic increases on the indicated interval. Indeed, the
coefficients of the fourth, third and second powers of $X-5a/4$
are, respectively,
\begin{gather*}
 418F,\qquad 2110a^3+5419a^2+60465a+120828,\\
 \frac{15975a^4+2942a^3+437563a^2+1784772a+526848}{4}.
\end{gather*}
The coefficient of the first power is positive since
\begin{align*}
 16F_2'\left(5a/4\right)
 &=a^3\left(53750a^2-115755a+461611\right)\\
 &\quad+7381460a^2+4459264a+623616 .
\end{align*}
Finally,
\begin{align*}
 \frac{128}{a}F_2\left(5a/4\right)
 &=135625a^5-603025a^4-3713290a^3\\
 &\quad+14733848a^2+14465536a+3287040 .
\end{align*}
For $a=5+u$ the right side is
\begin{align*}
 &135625u^5+2787600u^4+18132460u^3\\
 &\qquad+38111998u^2+5622891u+26737170.
\end{align*}
For $a=5/\left(1+u\right)$, multiplication by $\left(1+u\right)^5$
gives
\begin{align*}
 &3287040u^5+88762880u^4+690527320u^3\\
 &\qquad+1107713830u^2+105571395u+26737170 .
\end{align*}
Taking $u\ge0$ proves $qD_*\le V_*$ in both ranges of $X$.

To estimate the square in \eqref{hi:Alower}, put $q_*=V_*/D_*$.
We claim that
\[
 -1\le R-2Pq_*\le1 .
\]
Set $\tau=a/X\in\left[1/2,16/15\right]$. Multiplication of the
two expressions below by $9W\left(X+4\right)^4$ gives polynomials
in $X$ with the following coefficients of $X^i$.
\[
\begin{array}{c|rr}
 i&2PV_*-\left(R-1\right)D_*&\left(R+1\right)D_*-2PV_*\\ \hline
 0&0&9216\\
 1&64\left(83-24\tau\right)&64\left(240\tau+247\right)\\
 2&16\left(901-76\tau-96\tau^2\right)&16\left(96\tau^2+1924\tau-49\right)\\
 3&192\left(21+52\tau-24\tau^2\right)&24\left(192\tau^2+292\tau-25\right)\\
 4&359+3984\tau-2016\tau^2&2016\tau^2-168\tau-59\\
 5&\tau\left(359-240\tau\right)&\tau\left(240\tau-59\right)
\end{array}
\]
All entries are nonnegative on the stated interval, proving the claim.

It remains to treat $\left(R-2Pq\right)^2>W$. Since $q\le q_*$
and $W>1$, the claim implies $R-2Pq>1$. Completing the square gives
\[
 q\left(R+1-2Pq\right)\le\frac{\left(R+1\right)^2}{8P}.
\]
Thus, on writing $N_*=\left(2\xi/3\right)Z\le N_0$,
the right side of \eqref{hi:Alower} is bounded below by
\[
 \mathcal L\left(q\right)=V_*-qD_*+\frac{N_*+qa}{W}
 -\frac{\left(R+1\right)^2}{8PW}\left(R-1-2Pq\right).
\]
This expression is affine in $q$ and $\mathcal L\left(q_*\right)>0$.
Since $q\ge1/W$, it suffices to prove $\mathcal L\left(1/W\right)>0$.
Put $\eta=1/\tau\in\left[15/16,2\right]$. On setting $X=\eta a$,
we obtain the following coefficients for the polynomial
\[
 72W^2\left(X+4\right)^5\left(19X+12\right)\mathcal L\left(1/W\right).
\]
\[
\begin{array}{c|l}
 i & \text{Coefficient of }a^i\\ \hline
 1&12288\left(323\eta-288\right)\\
 2&9216\left(667\eta^2+208\eta-512\right)\\
 3&512\left(3659\eta^3+16344\eta^2+4632\eta-5760\right)\\
 4&1024\left(-367\eta^4+3887\eta^3+9972\eta^2-216\eta-864\right)\\
 5&96\eta\left(-2281\eta^4+3088\eta^3+64816\eta^2+21216\eta-6912\right)\\
 6&3\eta^2\left(-6641\eta^4-43064\eta^3+476128\eta^2+353280\eta-55296\right)\\
 7&9\eta^3\left(-1821\eta^3+13768\eta^2+21312\eta-1536\right)\\
 8&12\eta^5\left(209\eta+960\right).
\end{array}
\]
The constant coefficient vanishes. The first three rows are positive
at $\eta=15/16$ and increase with $\eta$. In rows four through seven,
use $\eta^4\le4\eta^2$, $\eta^3\le2\eta^2$ in the negative terms
and then $\eta\ge15/16$. Thus every displayed coefficient is
positive, which proves $\mathcal A\ge2+3\rho/2$.

We now deduce the positivity of $\mathcal B$ and $\mathcal C$.
The first inequality of \eqref{hi:auxdet} and $\lambda>0$ give
$\mathcal C>0$. Also,
\[
 \mathcal B=\mathcal A+\lambda\left(1-\frac{qU}{W}\right)
 -\left(\frac12-q\right)\left(\frac SW+UK\right).
\]
This is positive for $1/2\le q\le1$. If $q<1/2$, then
$W\ge1/q>2$. Since $c\le64/15$,
\[
 0<H+M=3+\left(2c+\frac43\right)\rho-\frac{13}{3}\rho^2
 \le3+10\rho-4\rho^2\le4+6\rho .
\]
We also have $0<2qP\le P\le4+6\rho$, so
$\left|d_2\right|\le4+6\rho$. As
$\left(1-2q\right)/W\le\left(W-2\right)/W^2\le1/8$,
\eqref{hi:auxdet} yields
\[
 \left(1-2q\right)\frac SW
 \le\frac{\left(4+6\rho\right)^2}{8}
 \le2+\frac{21}{2}\rho .
\]
Using $\lambda\ge16\rho/3$ and $\mathcal A\ge2+3\rho/2$ gives
\[
 2\mathcal B\ge
 4+3\rho+\frac{80}{9}\rho-\rho-2-\frac{21}{2}\rho>0 .
\]
\end{proof}

The coefficient $c_0$ in \eqref{hi:detlower} is paired with
$T\mathcal A/q$. We estimate this sum using a lower bound for $T$
in terms of the first two moments of the factors with $i\ge2$.
\begin{lemma}\label{hi:lead}
For $0<r<1$ one has
\[
 c_0+\left(2+\frac32\rho\right)\frac Tq>0 .
\]
\end{lemma}
\begin{proof}
It is convenient to put
\[
 O=\frac{3+\xi}{4}X+2\delta,\qquad
 M_*=\frac{4XW}{12+19X},\qquad R_0=3+\frac{21X}{16}.
\]
On multiplying the left-hand side by $3q/\left(2\xi\right)$
we obtain
\begin{equation}\label{hi:res}
 \mathcal F=\left(Z+\mu\right)\left(2+\frac qW\right)
 -qO-M_*\frac{\left(2q-\xi\right)^2}{q}+R_0T .
\end{equation}
Indeed, $\kappa-2d_1=H-P-1+N_0\left(1/W+2/q\right)$,
$3\left(P+1-H\right)/\left(2\xi\right)=O$ and
$3\beta/\left(2\xi\right)=M_*$. The right-hand side
of \eqref{hi:res} is concave in $q>0$, since the only
nonaffine term is $-M_*\xi^2/q$. By \eqref{hi:qrange} it is
enough to consider
\[
 q=\frac{1+\mu}{D_0},\qquad D_0=W\quad\text{or}\quad D_0=D_{\min}.
\]
Since $a\sigma=\delta+3T/2$ and $\sigma>\gamma$, we have
$T>2\left(\mu-\delta\right)/3$. A second lower bound comes
from \eqref{hi:third}. In fact, on putting
$U_*=a^2-\left(2a+3\right)\mu>0$, we have
\begin{equation}\label{hi:TU}
 TU_*=a\sigma\left(1+\mu\right)-\mu+x\sum_{i\ge2}\beta_i^3
 >\max\left\{\mu^2,\delta\left(1+\mu\right)-\mu\right\}.
\end{equation}

Suppose first that $\delta\le0$. In this case we may enlarge
the interval for $q$ by using $\left(a^2+5a+12\right)/\left(a+12\right)$
in place of $D_{\min}$ for every $a>0$. Then
$15a/16\le X\le a$, so $-\delta\le X/15$ and
\[
 Z\ge\left(1-\xi\right)\left(1+\xi-\frac4{15}\right)>0 .
\]
Using $T\ge2\left(\mu-\delta\right)/3$, we obtain
\begin{align*}
 \mathcal F&\ge
 \left(Z+\mu\right)\left(2+\frac qW\right)-qO
 -M_*\frac{\left(2q-\xi\right)^2}{q}\\
 &\quad+\left(2+\frac{7X}{8}\right)\left(\mu-\delta\right)
 =:\mathcal F_-\left(X,\mu\right).
\end{align*}
Keep $a$ and $D_0$ fixed. Since $q=\left(1+\mu\right)/D_0$
and $\left(2q-\xi\right)^2/q=4q-4\xi+\xi^2/q$, we have
\[
 \partial_\mu\mathcal F_-
 \ge4+\frac{7X}{8}-\frac{O+4M_*}{D_0}>0 .
\]
Indeed, $O\le X\le a$, $4M_*\le16W/19$ and $W\le2D_0$,
the latter inequality following from $a^2-3a+12>0$ for the
choice $D_0=\left(a^2+5a+12\right)/\left(a+12\right)$.

It remains to estimate $\mathcal F_-\left(X,0\right)$, where
$q=1/D_0$. Primes in the following calculation denote derivatives
with respect to $X$. From $\xi'=-\xi^2/4$ we obtain
\[
 Z'=\xi+\frac{\xi^3}{2}-\frac{\delta\xi^2}{4}
 \le\frac{47}{30}\xi,\qquad O'=\frac{11+\xi^2}{4}.
\]
As $M_*'>0$, the derivative of the term containing the square satisfies
\begin{align*}
 -\left(M_*\frac{\left(2q-\xi\right)^2}{q}\right)'
 &\le\frac{M_*\xi^2\left(\xi-2q\right)}{2q}
 \le\frac{2XW^2\xi^3}{12+19X}\le\frac X3 .
\end{align*}
Here $D_0\le W$, and $W\le1+16X/15$ gives both $W\xi^2\le2$
and $W\xi\le\left(12+19X\right)/12$. Finally,
\[
 -\left[\left(2+\frac{7X}{8}\right)\delta\right]'
 \le-2-\frac{49X}{60}.
\]
Combining these estimates with $1/W\le q\le1$ yields
\begin{align*}
 \partial_X\mathcal F_-\left(X,0\right)
 &\le\left(2+\frac1{1+X}\right)\frac{47\xi}{30}
 -\frac{11}{4\left(1+16X/15\right)}-2\\
 &=-\frac{1920X^3+1843X^2-273X+180}
 {60\left(X+1\right)\left(X+4\right)\left(16X+15\right)}<0 ,
\end{align*}
since $1843X^2-273X+180>0$.

Thus $\mathcal F\ge\mathcal F_-\left(a,0\right)$.
At $X=a$ we have $\delta=0$. For $D_0=W$, substitution gives
\begin{align*}
 &\frac{4W^2\left(a+4\right)^2\left(19a+12\right)}{a}
 \mathcal F_-\left(a,0\right)\\
 &\qquad=31a^4+1119a^3+1692a^2+928a+128>0 .
\end{align*}
For $D_0=\left(a^2+5a+12\right)/\left(a+12\right)$, we obtain
\begin{align*}
 &\frac{4W\left(a+4\right)^2\left(a+12\right)
 \left(19a+12\right)\left(a^2+5a+12\right)}{a}
 \mathcal F_-\left(a,0\right)\\
 &\qquad=31a^6+2695a^5+14900a^4+6576a^3\\
 &\qquad\quad-33984a^2+13824a+18432>0 .
\end{align*}
Indeed, the arithmetic--geometric mean inequality gives
$14900a^4+18432\ge32000a^2$ and $6576a^3+13824a\ge2000a^2$.

For the rest of the proof let $0\le\delta\le a$.
We keep the constant and linear terms in $\mu$ and use
\eqref{hi:TU} for the remainder. More precisely, set
\begin{align*}
 B_0&=\left(2D_0+\frac1W\right)Z-O
       -M_*\left(2-D_0\xi\right)^2,\\
 B_1&=2D_0+\frac{1+Z}{W}-O-4M_*
       +\frac{M_*\xi^2D_0^2}{1+3a/8}.
\end{align*}
Expanding the square in \eqref{hi:res} gives
\begin{align*}
 D_0\mathcal F&= B_0+\mu B_1+D_0R_0T+\frac{\mu^2}W\\
 &\quad+\mu M_*\xi^2D_0^2
 \left(\frac1{1+\mu}-\frac1{1+3a/8}\right)\\
 &\ge B_0+\mu B_1+D_0R_0T ,
\end{align*}
since $\mu<3a/8$.

We first treat $0<a\le4$. Here it suffices to take
$D_0=\left(a^2+5a+12\right)/\left(a+12\right)$.
Indeed, the value of \eqref{hi:res} at $q_1=\left(1+\mu\right)/W$
minus that at $q_2=\left(1+\mu\right)/D_0$ is
\[
 \left(q_2-q_1\right)
 \left[O-\frac{Z+\mu}W+M_*\left(4-\frac{\xi^2}{q_1q_2}\right)\right]>0 .
\]
To see this, use $O\ge3X/4+2\delta$, $Z\le X/2+\delta$ and
$\mu<a^2/9$ from Lemma~\ref{hi:mom} to get
\[
 WO-Z-\mu\ge\frac{1+3a}{4}X-\mu>0 .
\] Also,
$\xi^2/\left(q_1q_2\right)\le16WD_0/\left(a+4\right)^2\le4$
since $3a^3+4a^2\le64a\le44a+144$.

In this range we shall use
\begin{equation}\label{hi:smallB}
 B_0+\frac{\delta^2}2\ge\max\left\{0,\frac{a-2}4\right\},
 \qquad B_1+3\delta\ge\frac{4-a}3 .
\end{equation}
We give the algebraic details. Write
$D_* = W\left(a+12\right)^2\left(X+4\right)^2\left(19X+12\right)$
in this calculation. Put $h_0=\max\left\{0,\left(a-2\right)/4\right\}$.
The expression $4D_*\left(B_0+\delta^2/2-h_0\right)$ has degree
five in $\delta$.
The coefficients of $\delta^5$ and $\delta^4$ are
$38W\left(a+12\right)^2$ and
$W\left(a+12\right)^2\left(114a+119\right)$.
For $a\le2$ the constant term is positive by the calculation
of $\mathcal F_-\left(a,0\right)$. The linear term is
\begin{align*}
 &4\delta\left(187a^6+3435a^5+10381a^4-6792a^3\right.\\
 &\qquad\left.{}-8400a^2+69120a+32256\right)\ge0 ,
\end{align*}
since $6792a^3+8400a^2<69120a$.
The quadratic and cubic terms together are the product of
$2\left(a+12\right)\delta^2$ and an affine function of $\delta$. At $\delta=0,a$
its values are, respectively,
\begin{align*}
 &19a^5+880a^4+1785a^3-3962a^2-2232a+9408,\\
 &76a^5+1955a^4+3579a^3-5300a^2-2256a+9408 .
\end{align*}
They are positive on $0<a\le2$. For example, upon putting
$a=2/\left(1+u\right)$ and multiplying by $\left(1+u\right)^5$,
both have positive coefficients in $u$.

For $2\le a\le4$, denote the coefficients of $\delta^i$
by $b_i$. The four remaining coefficients are given by
\begingroup\small
\begin{align*}
 b_0/2&=6a^7+1047a^6+4243a^5-9260a^4-24320a^3\\
   &\qquad+57600a^2+85248a+27648,\\
 b_1&=691a^6+12101a^5+26854a^4-64128a^3-1408a^2
 +447744a+244224,\\
 b_2/\left(a+12\right)&=
 38a^5+1703a^4+2779a^3-8930a^2-800a+22752,\\
 b_3/\left(a+12\right)&=
 114a^4+2131a^3+3379a^2-2410a+408 .
\end{align*}
\endgroup
Each polynomial has positive coefficients in $a-2$, as is seen
by expanding at $2$. This proves the first part of \eqref{hi:smallB}.

For the second part, multiply $B_1+3\delta-\left(4-a\right)/3$
by $12\left(3a+8\right)D_*$. The two highest powers of $\delta$
have positive coefficients
\[
 57W\left(a+12\right)^2\left(3a+8\right),\qquad
 4\left(a+12\right)\left(3a+8\right)
 \left(85a^3+249a^2+1178a+4776\right)
\]
in degrees four and three. The quadratic coefficient is
\[
 2\left(a+12\right)\left(3a+8\right)
 \left(339a^4-185a^3-4152a^2+17528a+48480\right)>0 ,
\]
using $a\le4$. The linear and constant terms are $4\delta P_1+P_0$,
where
\begin{align*}
 P_1&=423a^7+7167a^6+5054a^5-200920a^4\\
    &\qquad -428048a^3+1423744a^2+4524288a+2635776,\\
 P_0&=507a^8+13163a^7+46792a^6-239712a^5-1379008a^4\\
    &\qquad+277504a^3+8911872a^2+12054528a+4423680 .
\end{align*}
For $0<a\le3$, substituting $a=3/\left(1+u\right)$
and multiplying by $\left(1+u\right)^7$ and
$\left(1+u\right)^8$, respectively, gives polynomials with
positive coefficients. For clarity, their coefficients in increasing
order are
\begingroup\small
\begin{align*}
 &8568486,\ 76584339,\ 270142002,\ 429342696,\ 348356304,\\
 &\qquad 149602176,\ 32023296,\ 2635776,\\[2pt]
 &24562332,\ 282700233,\ 1350490536,\ 2687465952,\ 2704249152,\\
 &\qquad 1495895040,\ 457214976,\ 71553024,\ 4423680 .
\end{align*}
\endgroup
For $a=3+u$ and $0\le u\le1$, we have
\begin{align*}
 P_1&\ge8568486-5534979u-1047314u^2>0,\\
 P_0&\ge24562332-28733859u+6592689u^2>0.
\end{align*}
The second quadratic decreases on $\left[0,1\right]$.
This proves \eqref{hi:smallB}.

We now combine these bounds. For $a\le4$,
\[
 \frac{D_0R_0}{a^2}\ge\frac32+\frac\delta5,\qquad
 \frac{U_*}{a^2}\le 1-\frac{11}{16}\mu .
\]
For the first inequality, the coefficient of $\delta$ satisfies
\[
 \frac{21D_0}{16a^2}
 =\frac{21}{16}\frac{1+5/a+12/a^2}{a+12}
 \ge\frac{63}{256}>\frac15 .
\]
The constant term is at least $3/2$ since
$a^3+45a^2\le196a\le164a+192$. The second inequality
follows from $2/a+3/a^2\ge11/16$. In particular
$1-11\mu/16>0$ by \eqref{hi:TU}.
Also,
\[
 \max\left\{0,\frac{a-2}4\right\}+\frac{4-a}3\mu
 \ge\min\left\{\frac{2\mu}3,\frac12\right\}
\]
by linearity on each side of $a=2$. It follows from
\eqref{hi:smallB} and \eqref{hi:TU} that $D_0\mathcal F$ is greater than
\begin{align*}
 &\min\left\{\frac{2\mu}3,\frac12\right\}
 -\frac{\delta^2}2-3\delta\mu\\
 &\qquad+\frac{3/2+\delta/5}{1-11\mu/16}
 \max\left\{\mu^2,\delta\left(1+\mu\right)-\mu\right\}.
\end{align*}
As a function of $\delta$ this is concave on $\left[0,\mu\right]$
and quadratic on $\left[\mu,4\right]$. Its right derivative at
$\mu$ is $4\left(63\mu^2-46\mu+30\right)/
\left(5\left(16-11\mu\right)\right)>0$. Thus its minimum is
attained at $0,\mu$ or $4$. Positivity at zero is immediate.
At $\mu$ and $4$, multiplication by $16-11\mu>0$ gives the
smaller of the two entries in the corresponding row below.
\[
\begin{array}{c|cc}
 \delta&2\mu/3&1/2\\ \hline
 \mu&\mu\left(1251\mu^2-1180\mu+320\right)/30&
 \left(417\mu^3-320\mu^2-55\mu+80\right)/10\\
 4&2\left(935\mu^2+128\mu+144\right)/15&
 \left(1320\mu^2+9\mu+272\right)/10
\end{array}
\]
All entries are positive. For the cubic in the first row use
\[
 417\mu\left(\mu-\frac35\right)^2+
 \frac2{25}\left(2255\mu^2-2564\mu+1000\right).
\]
This completes the case $a\le4$.

Suppose finally that $a\ge4$, so that $D_0=a-1$ or $D_0=a+1$.
Write $j=\delta/a\in\left[0,1\right]$. In this range we need
a bound uniform as $a$ tends to infinity. By \eqref{hi:TU},
\begin{align*}
 a^2T
 &=TU_*+\left(2a+3\right)\mu T\\
 &>\delta+\left(\delta-1\right)\mu
       +\frac{2a+3}{a^2}\mu^3 .
\end{align*}
Indeed, $T>\mu^2/U_*>\mu^2/a^2$. The cubic term will control
the linear term in $\mu$. Set
\[
 C_0=B_0+\frac{D_0R_0}{a^2}\delta,\qquad
 C_1=B_1+\frac{D_0R_0}{a^2}\left(\delta-1\right).
\]
We shall prove
\begin{equation}\label{hi:largeB}
 \frac{C_0}{a}\ge\frac{11}{50}+\frac32j,\qquad
 C_1\ge-\frac85-8j+2j^2 .
\end{equation}
For the first estimate, multiply
$C_0-11a/50-3\delta/2$ by
$400a^2W\left(X+4\right)^2\left(19X+12\right)$.
For $D_0=a-1$ the coefficients in increasing powers of $\delta$ are
\begingroup\small
\begin{align*}
 &4a^3\left(357a^4+29149a^3-68908a^2-183424a-90624\right),\\
 &68359a^6+182420a^5-984439a^4-1512100a^3
       -867600a^2-580800a-230400,\\
 &4\left(23621a^5-21887a^4-204083a^3-186075a^2-203400a-145200\right),\\
 &2\left(12589a^4-38386a^3+8075a^2-163350a-203400\right),\\
 &100W\left(76a^2+690a-1089\right),\qquad 9975\left(a^2-1\right).
\end{align*}
\endgroup
Each is positive for $a\ge4$. For instance, in the fourth
expression $12589a-38386\ge11970$ and
$11970a^3+8075a^2>163350a+203400$. In the first three expressions
divide by $a^5,a^4,a^4$, respectively. The quotients are
increasing and positive at $4$.
For $D_0=a+1$ the constant coefficient becomes
\[
 4a^3\left(357a^4+23949a^3+29892a^2+10176a-1024\right)>0 .
\]
Every coefficient of positive degree in $\delta$ increases with
this change of $D_0$. Indeed, the difference of the two
expressions for $C_0$ is
$4Z+8M_*\xi-4aM_*\xi^2+2R_0\delta/a^2$.
After multiplication by the common denominator, the only
potentially negative contribution in positive degree comes from
$-4aM_*\xi^2$, which is linear in $X$ after multiplication.
Its linear term is dominated by that of $8M_*\xi$, since
$2\left(2a+4\right)>4a$.

For $C_1$ the smaller value is at $D_0=a-1$. In fact, the
derivative in $D_0$ is at least $2-R_0/a^2>0$ since $X\le2a$.
For fixed $j$, the limit of $C_1/a$ as $a\to\infty$ is
\[
 Q_0\left(j\right)=\frac{31}{76}-\frac{23}{16}j+\frac{21}{16}j^2>0 .
\]
We subtract $\left(a-4\right)Q_0\left(j\right)$ to exhibit
the cancellation in the remaining terms. Multiplying
\[
 C_1+\frac85+8j-2j^2-\left(a-4\right)Q_0\left(j\right)
\]
by $1520a^2W\left(3a+8\right)\left(X+4\right)^2
\left(19X+12\right)$ and using $X=a\left(1+j\right)$ gives
a polynomial of degree five in $j$. The constant and linear
coefficients are
\begingroup\small
\begin{align*}
 &657709a^7-1091708a^6-4736573a^5-3444804a^4\\
 &\qquad+3563824a^3+17193792a^2+20282880a+7004160,\\
 &a\left(597997a^6-138543a^5+3856208a^4+16015628a^3\right.\\
 &\qquad\left.{}+16107520a^2+16324800a+10652160\right).
\end{align*}
\endgroup
The first has positive coefficients in $a-4$ and the second is
positive since $a\ge4$. After removing the common factor
$a^2\left(3a+8\right)$ the coefficients of $j^2$ through $j^5$ are
\begingroup\small
\begin{align*}
 &2\left(66067a^4+843626a^3+1978169a^2+1029610a+143640\right),\\
 &38a\left(8941a^3+51011a^2+59720a+22210\right),\\
 &95a^2W\left(2565a+4571\right),\qquad 55955a^3W .
\end{align*}
\endgroup
This proves \eqref{hi:largeB}.

Moreover, $D_0R_0\left(2a+3\right)/a^2\ge17+10j$.
For $D_0=a-1$ the difference, multiplied by $16a^2$ and
written with $u=a-4$, is
\[
 42\left(1+j\right)u^3+\left(349+365j\right)u^2
 +\left(761+841j\right)u+4+212j>0 .
\]
Since $\mu/a=\gamma$, it follows that
\[
 \frac{D_0\mathcal F}{a}>
 \frac{11}{50}+\frac32j-\left(\frac85+8j-2j^2\right)\gamma
                   +\left(17+10j\right)\gamma^3 .
\]
Apply the arithmetic--geometric mean inequality to the two
equal halves of the constant term and the cubic term in $\gamma$.
It suffices to prove
\[
 27\left(\frac{11}{50}+\frac32j\right)^2\left(17+10j\right)
 -4\left(\frac85+8j-2j^2\right)^3>0 .
\]
Denote this difference by $P_*\left(j\right)$. On
$2/5\le j\le1$, put $u=j-2/5$. Then
\begin{align*}
 62500P_*\left(j\right)
 &=2000000u^4\left(u^2-\frac{48}5u+24\right)\\
 &\quad+58448750u^3+13726875u^2+2185080u+1349327>0 .
\end{align*}
On $0<j\le2/5$, put $j=2/\left(5\left(1+u\right)\right)$.
Then
\begin{align*}
 62500\left(1+u\right)^6P_*\left(j\right)
 &=364475u^6+3943050u^5+14684025u^4\\
 &\quad+23290700u^3+18066045u^2+7221930u+1349327>0.
\end{align*}
Since $P_*\left(0\right)>0$, this proves the lemma.
\end{proof}

We can now complete the two radial estimates.
\begin{proof}[Proof of Lemma~\ref{hi:signs}]
We have shown $L>0$ and $y>0$ in \eqref{hi:split} and the
discussion following it. Logarithmic differentiation of
$Y=r\ell y$ and Lemma~\ref{hi:radialder} give
\[
 r\left(\frac{y'}y-\frac DL\right)
 =\frac{\dot Y}Y-\frac{\dot\ell+\ell+d}{\ell}
 =\frac{N}{Y\ell}>0 .
\]
By Lemmas~\ref{hi:abc} and~\ref{hi:lead}, both terms on the
right of \eqref{hi:detlower} are positive. Finally,
$J=r\ell\left(y-A\right)$ and $t=s/\left(r\left(1-sA\right)\right)$
give
\[
 \ell-tJ=\ell\frac{1-sy}{1-sA}.
\]
Dividing $\mathcal D>0$ by $Y=r^2Ly$ proves the second
inequality in \eqref{hi:ineq}.
\end{proof}

\Needspace{11\baselineskip}
\par\medskip\noindent
\textbf{Data availability.}
All quantities used in the proofs are specified in this article.
\par\medskip\noindent
\textbf{Conflict of interest.}
The authors declare that they have no conflicts of interest.

\par\medskip\noindent
\textbf{Use of artificial intelligence.}
The authors used OpenAI Codex to assist with polishing the English
text and with the symbolic calculations and algebraic estimates
in Section~\ref{sec:signs}.
The authors take responsibility for the mathematical arguments
and conclusions of this article.

\end{document}